\pdfoutput=1
\documentclass[11pt,a4paper]{article}
\usepackage[margin=2.6cm]{geometry}
\usepackage[T1]{fontenc}
\usepackage{lmodern}
\usepackage{microtype}
\usepackage{amsmath,amssymb,amsthm}
\usepackage{tikz}
\usetikzlibrary{decorations.pathreplacing,calc}
\usepackage{tabularray}
\usepackage{enumitem}
\usepackage{hyperref}

\newtheorem{theorem}{Theorem}[section]
\newtheorem{lemma}[theorem]{Lemma}
\newtheorem{proposition}[theorem]{Proposition}
\newtheorem{corollary}[theorem]{Corollary}
\theoremstyle{definition}
\newtheorem{definition}[theorem]{Definition}
\newtheorem{remark}[theorem]{Remark}
\newtheorem{example}[theorem]{Example}

\newcommand{\cc}[1]{\textup{\textsf{#1}}}
\newcommand{\Pclass}{\cc{P}}
\newcommand{\NP}{\cc{NP}}
\newcommand{\Wone}{\cc{W[1]}}
\newcommand{\Free}{\mathrm{Free}}
\newcommand{\IR}{\mathrm{IR}}
\newcommand{\pn}{\mathrm{pn}}
\newcommand{\tw}{\mathrm{tw}}
\newcommand{\cS}{\mathcal{S}}
\newcommand{\cZ}{\mathcal{Z}}
\newcommand{\cQ}{\mathcal{Q}}
\newcommand{\UDS}{\textup{\textmd{\textsc{upper dominating set}}}}
\newcommand{\UIR}{\textup{\textmd{\textsc{upper irredundance}}}}
\newcommand{\MIS}{\textup{\textmd{\textsc{independent set}}}}
\newcommand{\MDS}{\textup{\textmd{\textsc{dominating set}}}}
\newcommand{\cl}[1]{\mathsf{#1}}
\newcommand{\word}[1]{\texttt{#1}}

\tikzset{
  inV/.style={circle,fill,inner sep=1.6pt},
  outV/.style={circle,draw,fill=white,inner sep=1.6pt},
  inT/.style={rectangle,fill,inner sep=2.2pt},
  outT/.style={rectangle,draw,fill=white,inner sep=2.2pt}
}

\title{The class of tripods is a boundary class for upper domination and upper irredundance}
\author{Shahid Hussain\thanks{Department of Computer Science, Institute of Business Administration, Karachi, Pakistan. Email: shahidhussain@iba.edu.pk}}
\date{}

\newcommand{\wordpath}[5]{\begin{scope}[yshift=#1]
\draw (0,0)--(#5,0);
\node[#2] at (0,0) {};
\foreach \c [count=\i] in {#3} {\ifnum\c=1 \node[inV] at (\i,0) {}; \else \node[outV] at (\i,0) {}; \fi}
\node[#4] at (#5,0) {};
\end{scope}}

\begin{document}
\maketitle

\begin{abstract}
An upper dominating set of a graph is a minimal dominating set of maximum cardinality, and
an upper irredundant set is an irredundant set of maximum cardinality.
Finding either set is \NP{}-hard.
If $\Pclass\neq\NP$, a class of graphs defined by finitely many forbidden induced subgraphs is hard for a problem if and only if it contains a boundary class for the problem.
Only one boundary class was known for upper domination, and it was suggested that the class $\cS$ of forests of tripods is another one.
We prove that $\cS$ is a boundary class for upper domination and also for upper irredundance.
The proof rests on an identity for subdivisions:
if every edge of a graph $H$ with $m$ edges is replaced by a path with $4j$ internal vertices, then
both the upper domination number and the upper irredundance number of the resulting graph are equal to $\IR(H)+2jm$.
We prove the identity by describing minimal dominating sets and irredundant sets on paths through the gaps between their vertices.
As a consequence, both problems are \NP{}-hard on planar graphs of maximum degree $3$ with arbitrarily large girth in which the vertices of degree $3$ are arbitrarily far apart.
\end{abstract}



\section{Introduction}

All graphs in this paper are finite, simple, and undirected.
In a graph $G$, a set $D\subseteq V(G)$ is \emph{dominating} if every vertex outside $D$ has a neighbor in $D$, and
a dominating set is \emph{minimal} if no proper subset of it is dominating.
We define the \emph{upper domination number} $\Gamma(G)$ as the maximum cardinality of a minimal dominating set of $G$.
The problem of computing $\Gamma(G)$ is called \UDS{}.
It is \NP{}-hard \cite{CFHJ90}.
It remains \NP{}-hard, and is even APX-hard, on cubic graphs \cite[Theorem~4]{BBCJ16}, and it is \NP{}-hard on planar subcubic graphs \cite[Theorem~5]{BBCJ16}; see also \cite{BBC18}.
It is \Wone{}-hard when parameterized by the size of the solution, and
it does not admit an $n^{1-\varepsilon}$-approximation unless $\Pclass=\NP$ \cite{BBC18}.
On the other hand, it can be solved in polynomial time on bipartite graphs \cite{CFPT81}, on chordal graphs \cite{JP90}, and
on graphs of bounded clique-width \cite{CMR00}.
A related parameter is the \emph{upper irredundance number} $\IR(G)$, the maximum size of an irredundant set (defined in Section~\ref{sec:prelim}).
The problem of computing it is called \UIR{}, and it is \NP{}-hard as well \cite{FFHJ94}.
A set of vertices is \emph{independent} if no two of its vertices are adjacent.
The \emph{independence number} $\alpha(G)$ is the maximum size of an independent set of $G$, and the problem of computing it is called \MIS{}.
We denote by $\Delta(G)$ the maximum degree of $G$, and we call $G$ \emph{subcubic} if $\Delta(G)\le 3$.

The natural question is when these hard problems become easy.
For upper domination and classes defined by one forbidden induced subgraph the answer is known:
by \cite{AHL18}, the problem is polynomial on $\Free(H)$ if $H$ is an induced subgraph of $P_4$ or of $2K_2$, and \NP{}-hard otherwise.
For classes defined by finitely many forbidden induced subgraphs we use the notion of a \emph{boundary class} \cite{Ale03,AKL04,ABKL07}.
If $\Pclass\neq\NP$, such a class is hard for a problem if and only if it contains a boundary class for the problem (Theorem~\ref{thm:Alekseev}).
So a complete list of boundary classes settles the complexity of the problem on all finitely defined classes.

The first boundary class for \UDS{} was found in \cite{AHL18}.
It is the hereditary closure $\cQ^*(\cS)$ of the graphs obtained from forests of tripods by subdividing every edge once and then making both color classes into cliques.
Since \UDS{} is also \NP{}-hard on triangle-free graphs \cite{AHL18} and $\cQ^*(\cS)$ contains triangles, there must be at least one more boundary class.
The class $\cS$ of forests of tripods is a boundary class for \MIS{} \cite{Ale03}, for \MDS{} \cite{AKL04}, and
for several other problems \cite{ABKL07,KLMT11}.
In the concluding section of \cite{AHL18} the authors expressed the belief that $\cS$ is also a boundary class for \UDS{}, and this question was left open there.
In this paper, we answer it, and we obtain the same result for \UIR{}.

\begin{theorem}\label{thm:main-intro}
\begin{enumerate}[label=(\alph*)]
  \item For every $k\ge 3$, \UDS{} and \UIR{} are \NP{}-hard on planar graphs in $\cZ_k$.
  \item If $\Pclass\neq\NP$, then the class $\cS$ of forests of tripods is a boundary class for \UDS{} and for \UIR{}.
\end{enumerate}
\end{theorem}

The classes $\cZ_k$, $k\ge 3$, are defined in Section~\ref{sec:prelim}.
Roughly speaking, $\cZ_k$ consists of the subcubic graphs of girth greater than $k$ in which the vertices of degree $3$ are far apart, and
$\cS=\bigcap_k\cZ_k$ (Lemma~\ref{lem:intersection}).
Hardness on $\cZ_k$ is typically proved by subdividing edges so that the optimum changes by a fixed amount \cite{Ale03,AKL04}.
For \MIS{} this works with a double subdivision, since $\alpha(G^{(2)})=\alpha(G)+|E(G)|$, and
for \MDS{} with a triple subdivision, since $\gamma(G^{(3)})=\gamma(G)+|E(G)|$, where $\gamma$ is the domination number.
In both cases the parameter of $G^{(L)}$ is expressed through the same parameter of $G$.
For upper domination this is not possible in general, and we compare $\Gamma(G^{(L)})$ with the upper irredundance number of $G$ and not with $\Gamma(G)$.
Our main tool is the following identity, in which $G^{(L)}$ denotes the graph obtained from $G$ by replacing every edge with a path having $L$ internal vertices.

\begin{theorem}\label{thm:subdiv-intro}
For every graph $H$ with $m$ edges and every $j\ge 1$, we have
\[
  \Gamma\bigl(H^{(4j)}\bigr)=\IR\bigl(H^{(4j)}\bigr)=\IR(H)+2jm.
\]
\end{theorem}

So a uniform subdivision transforms upper irredundance into upper domination.
Theorem~\ref{thm:subdiv-intro} is the principal technical result of the paper, and it is proved in Section~\ref{sec:subdiv}.
The hardness results of Theorem~\ref{thm:main-intro} are consequences of this identity:
part (a) follows from it together with Theorem~\ref{thm:IR}, and
part (b) follows from part (a) together with a bound on the tree-width (Lemma~\ref{lem:tw}), which
gives the minimality of $\cS$ among limit classes.
The novelty of the results considered in this paper is connected with the following.
First, Theorem~\ref{thm:subdiv-intro} gives an exact formula for both parameters of $H^{(4j)}$ for every graph $H$, and
the value is expressed through $\IR(H)$ even for the upper domination number, although $\Gamma(H)$ and $\IR(H)$ may differ.
For instance, the truncated triangular prism $T$ (the cubic graph on $18$ vertices obtained from the triangular prism by replacing every vertex with a triangle) has $\Gamma(T)=6$ and $\IR(T)=7$;
it has $27$ edges, so Theorem~\ref{thm:subdiv-intro} gives $\Gamma(T^{(4)})=7+54=61$ and not $\Gamma(T)+54=60$.
Second, its proof is elementary.
We describe minimal dominating sets and irredundant sets of a path through the gaps between consecutive vertices of the set, and
a pairing argument on these gaps gives all the bounds we need.
Third, Theorem~\ref{thm:subdiv-intro} gives the hardness of both problems on $\cZ_k$ at once, that is,
on planar subcubic graphs in which both the girth and the distances between vertices of degree $3$ are arbitrarily large.

The idea of the proof of Theorem~\ref{thm:subdiv-intro} is as follows.
An irredundant set $D$ of $H^{(4j)}$ consists of a set $X$ of vertices of $H$ and, on each subdivided edge, a set of internal vertices.
What happens at the ends of such a path is recorded by a few bits: whether the path dominates its end, whether it gives its end a private neighbor, and whether one of its own vertices needs the end as a private neighbor.
We show that a path with $4j$ internal vertices contains at most $2j$ vertices of $D$, and
that certain behaviors at its ends force it to contain fewer.
For example, if both ends are in $D$ and the path gives one of them a private neighbor, or
if one end is in $D$ and the path does not dominate the other end, then the path contains at most $2j-1$ vertices of $D$.
For the lower bound we start from a maximum irredundant set $X$ of $H$ and choose, on every edge, a set of $2j$ vertices that dominates the vertices outside $X$ and gives every vertex of $X$ with a neighbor in $X$ a private neighbor.
For the upper bound we take an arbitrary irredundant set $D$ of $H^{(4j)}$ and delete from $X$ the vertices that prevent it from being irredundant in $H$.
Each deleted vertex is paid for by a lost vertex on some path, and an injection shows that no lost vertex pays twice.
For the length $4j$ every behavior that the lower bound needs is realized by exactly half of the path, by the periodic words of Lemma~\ref{lem:constructions}.
For odd lengths the subdivision is bipartite and no such identity can hold unless $\Pclass=\NP$, and
for length $2$ the identity fails (Remark~\ref{rem:L}).

Two ingredients of the paper are known.
The \NP{}-hardness of \UIR{} on planar cubic graphs is due to Bazgan, Brankovic, Casel, and
Fernau \cite{BBCF16,BBCF20}, and the gadget $R$ of Section~\ref{sec:IR} is the gadget used in \cite[Theorem~4]{BBCJ16} for \UDS{} on cubic graphs.
Our contribution in Section~\ref{sec:IR} is the exact formula $\IR(G^R)=\alpha(G)+3|E(G)|$ for this gadget, which
we include to keep the paper self-contained (Theorem~\ref{thm:IR});
the proof of Theorem~\ref{thm:main-intro}(a) could equally start from the result of \cite{BBCF16}.

This paper consists of eight sections.
In Section~\ref{sec:prelim} we give definitions and known results.
In Section~\ref{sec:types} we decompose minimal dominating sets and irredundant sets of a graph along copies of a two-terminal gadget.
In Section~\ref{sec:IR} we consider upper irredundance on subcubic planar graphs.
In Section~\ref{sec:paths} we study paths with $4j$ internal vertices, and in Section~\ref{sec:subdiv} we prove Theorem~\ref{thm:subdiv-intro}.
Section~\ref{sec:main} contains the proof of Theorem~\ref{thm:main-intro}, and Section~\ref{sec:concl} contains concluding remarks and open problems.

\section{Preliminaries}\label{sec:prelim}

\subsection{Domination and irredundance}

Graphs may have isolated vertices, and an edgeless graph is allowed in all statements;
in particular, the graph $H$ in Theorem~\ref{thm:subdiv-intro} is arbitrary.
For a vertex $v$ of a graph $G$ we denote by $N(v)$ the neighborhood of $v$ and by $N[v]=N(v)\cup\{v\}$ its closed neighborhood.
For $S\subseteq V(G)$ we write $N[S]=\bigcup_{v\in S}N[v]$.
For $v\in S$, the set of \emph{private neighbors} of $v$ with respect to $S$ is
\[
  \pn(v,S)=N[v]\setminus N[S\setminus\{v\}].
\]
Thus $v\in\pn(v,S)$ if and only if $v$ has no neighbor in $S$, and a vertex $w\notin S$ belongs to $\pn(v,S)$ if and only if $N(w)\cap S=\{v\}$.
We say that $S$ is \emph{irredundant} if $\pn(v,S)\neq\emptyset$ for every $v\in S$.
The following facts are standard \cite{CHM78,HHS98}.

\begin{proposition}\label{prop:basic}
Let $G$ be a graph.
\begin{enumerate}[label=(\alph*)]
  \item A dominating set is minimal if and only if it is irredundant.
  \item Every subset of an irredundant set is irredundant.
    Every independent set is irredundant, and adding an isolated vertex to an irredundant set keeps it irredundant.
  \item $\alpha(G)\le\Gamma(G)\le\IR(G)$.
\end{enumerate}
\end{proposition}

\subsection{Boundary classes}

A class of graphs is \emph{hereditary} if it is closed under taking induced subgraphs.
For a set $M$ of graphs, $\Free(M)$ denotes the class of graphs containing no graph from $M$ as an induced subgraph.
Every hereditary class has this form, and we say that it is \emph{finitely defined} if $M$ can be chosen finite.
Let $\Pi$ be an \NP{}-hard graph problem.
We say that a hereditary class is \emph{$\Pi$-hard} if $\Pi$ is \NP{}-hard on it.
A hereditary class $X$ is a \emph{limit class} for $\Pi$ if $X=\bigcap_{i\ge 1}X_i$ for a sequence $X_1\supseteq X_2\supseteq\cdots$ of $\Pi$-hard classes.
A minimal limit class is called a \emph{boundary class}.

\begin{theorem}[\cite{Ale03,ABKL07}]\label{thm:Alekseev}
Assume $\Pclass\neq\NP$ and let $\Pi$ be an \NP{}-hard graph problem.
\begin{enumerate}[label=(\alph*)]
  \item A finitely defined class containing a limit class for $\Pi$ is $\Pi$-hard.
  \item A finitely defined class is $\Pi$-hard if and only if it contains a boundary class for $\Pi$.
\end{enumerate}
\end{theorem}

Part (a) is easy to see.
If $\Free(M)$ contains $X=\bigcap_i X_i$ and $M$ is finite, then every graph of $M$ is outside some $X_i$.
Hence there is an $i$ such that $X_i$ contains no graph of $M$, and since $X_i$ is hereditary, $X_i\subseteq\Free(M)$.

\begin{figure}[ht]
  \centering
  \begin{tikzpicture}[v/.style={circle,fill,inner sep=1.4pt},x=0.8cm,y=0.8cm]
    \node[v] (c) at (0,0) {};
    \foreach \i in {1,2,3} {\node[v] (a\i) at (-\i,0) {};}
    \draw (c)--(a1)--(a2)--(a3);
    \foreach \i in {1,2} {\node[v] (b\i) at (0.7*\i,0.7*\i) {};}
    \draw (c)--(b1)--(b2);
    \foreach \i in {1,2} {\node[v] (d\i) at (0.7*\i,-0.7*\i) {};}
    \draw (c)--(d1)--(d2);
    \node at (-0.8,-1.6) {$S_{3,2,2}$};
    \begin{scope}[xshift=5.5cm]
      \foreach \i in {0,1,2,3} {\node[v,label=above:$v_{\i}$] (p\i) at (\i,0) {};}
      \draw (p0)--(p1)--(p2)--(p3);
      \node[v] (l1) at (-0.8,0.7) {}; \node[v] (l2) at (-0.8,-0.7) {};
      \node[v] (r1) at (3.8,0.7) {}; \node[v] (r2) at (3.8,-0.7) {};
      \draw (l1)--(p0)--(l2); \draw (r1)--(p3)--(r2);
      \node at (1.5,-1.6) {$H_3$};
    \end{scope}
  \end{tikzpicture}
  \caption{The tripod $S_{3,2,2}$ (left) and the graph $H_3$ (right).}\label{fig:tripodH}
\end{figure}
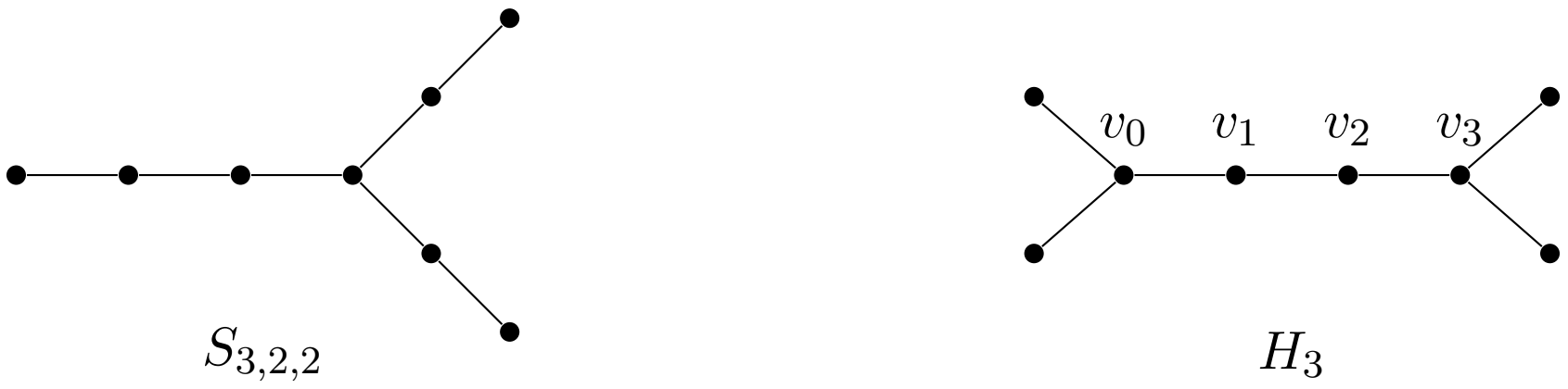

A \emph{tripod} is a tree with at most three leaves.
In other words, it is a path or a graph $S_{a,b,c}$ obtained from three paths with $a,b,c\ge 1$ edges by identifying one endpoint of each.
A \emph{forest of tripods} is a graph in which every connected component is a tripod, and we denote by $\cS$ the class of forests of tripods.
For $n\ge 1$, let $H_n$ be the tree obtained from a path $v_0v_1\cdots v_n$ by adding two pendant vertices at $v_0$ and two pendant vertices at $v_n$.
So $H_n$ has exactly two vertices of degree $3$, and they are at distance $n$.
We index $H_n$ by this distance and keep this convention throughout.
Following \cite{Ale03}, where the graphs $H_n$ may be indexed differently, for $k\ge 3$ we define
\[
  \cZ_k=\Free(C_3,C_4,\dots,C_k,H_1,H_2,\dots,H_k)\cap\{G:\Delta(G)\le 3\}.
\]
Here the four pendant vertices of $H_n$ are distinct.
Each $\cZ_k$ is finitely defined, because the graphs of maximum degree at most $3$ are exactly the graphs that contain none of the finitely many graphs on $5$ vertices with a vertex of degree $4$.
Since $\cZ_{k+1}$ forbids more graphs than $\cZ_k$, we have $\cZ_3\supseteq\cZ_4\supseteq\cdots$.
The \emph{girth} of a graph is the length of a shortest cycle in it;
since a shortest cycle is induced, a graph is $(C_3,\dots,C_k)$-free if and only if its girth is greater than $k$.
Figure~\ref{fig:tripodH} shows a tripod and the graph $H_3$.

\begin{lemma}\label{lem:intersection}
$\bigcap_{k\ge3}\cZ_k=\cS$.
\end{lemma}

\begin{proof}
A forest of tripods has maximum degree at most $3$ and no cycles, and each of its components has at most one vertex of degree~$3$.
Every graph $H_n$ has two vertices of degree~$3$ in one component, so
a forest of tripods contains no $C_i$ and no $H_i$, and $\cS\subseteq\cZ_k$ for every~$k$.
Conversely, let $G\in\cZ_k$ for every $k$.
A shortest cycle of $G$ would be an induced cycle, so $G$ has no cycles, and $\Delta(G)\le3$.
Suppose that a component of $G$ has two vertices of degree $3$, and choose two of them, $b$ and $b'$, at distance $d$.
Since $G$ is a forest, the path between them is unique (for $d=1$ it is the edge $bb'$), the two neighbors of $b$ and the two neighbors of $b'$ outside this path are four distinct vertices, and
together with the path they induce $H_d$, because any further edge would close a cycle.
This contradicts $G\in\cZ_k$ for $k=\max(3,d)$.
So every component of $G$ is a tree with maximum degree at most $3$ and at most one vertex of degree $3$, that is, a tripod.
\end{proof}

\begin{example}
The cycle $C_6$ has girth $6$, maximum degree $2$, and no vertex of degree $3$, so $C_6\in\cZ_5$ and $C_6\notin\cZ_6$.
The graph $H_4$ is a tree whose two vertices of degree $3$ are at distance $4$.
It contains no $H_i$ with $i\le 3$, so $H_4\in\cZ_3$, but $H_4\notin\cZ_4$.
The tripod $S_{3,2,2}$ of Figure~\ref{fig:tripodH} belongs to every $\cZ_k$.
In general, a graph of maximum degree at most $3$ with girth $g$ lies outside $\cZ_k$ for every $k\ge g$, and
a forest of maximum degree at most $3$ with two vertices of degree $3$ at distance $d$ lies outside $\cZ_k$ for every $k\ge\max(3,d)$.
For graphs with cycles the distance alone does not decide membership:
$K_{3,3}$ has adjacent vertices of degree $3$, but
it lies in $\cZ_3$, since it is triangle-free and has no induced $H_1$, $H_2$, or $H_3$.
\end{example}

For a graph $G$ and an integer $L\ge 1$ we denote by $G^{(L)}$ the graph obtained from $G$ by replacing every edge with a path having $L$ internal vertices;
the superscript in parentheses always denotes this subdivision and never a power of $G$.
We denote by $\tw(G)$ the tree-width of~$G$.
Table~\ref{tab:notation} lists the notation that is introduced in the following sections.

\begin{table}[ht]
  \centering
  \small
  \begin{tblr}{colspec={l X[l] l},hline{1,Z}={0.08em},hline{2}={0.05em},row{1}={font=\bfseries}}
    symbol & meaning & where \\
    $\pn(v,S)$ & private neighbors of $v$ with respect to $S$ & Sec.~\ref{sec:prelim} \\
    $I(F)$, $a_u,a_v$ & internal vertices of a gadget, neighbors of the terminals & Def.~\ref{def:gadget} \\
    $\sigma$, $(\varepsilon_t,s_t,r_t,p_t)$ & type $(\varepsilon_u,\varepsilon_v;s_u,s_v;r_u,r_v;p_u,p_v)$ of a set $J\subseteq I(F)$ and its four entries at a terminal $t$ & Def.~\ref{def:type} \\
    $\tau_F,\tau^w_F$ & maximum size of a locally / weakly admissible set of a given type & Def.~\ref{def:type} \\
    $c_t,q_t,\pi_t$ & numbers of copies at $t$ with $s_t=1$, $r_t=1$, $p_t=1$ & Lemma~\ref{lem:decomp} \\
    $\cl{A},\dots,\cl{F}$ & end classes of a set in a path & Table~\ref{tab:classes} \\
    $g_t$, $\ell_t,\rho_t$ & gaps, left and right values & Sec.~\ref{sec:gaps} \\
    $\gamma(a),\theta(a)$ & lower bounds on the first two gaps for class $a$ & Table~\ref{tab:classes} \\
    $\mu,\xi,\eta,\omega$ & quantities defining the defect $\omega(a,b)$ & Table~\ref{tab:omega} \\
    $o(\sigma),o^w(\sigma)$ & offsets $\tau_{4j}(\sigma)-2j$ and $\tau^w_{4j}(\sigma)-2j$ & Cor.~\ref{cor:Pfacts} \\
  \end{tblr}
  \caption{Notation.}\label{tab:notation}
\end{table}

\section{Two-terminal gadgets and types}\label{sec:types}

In this section, we show that minimal dominating sets and irredundant sets of a graph built from gadgets can be studied one gadget at a time.

\begin{definition}\label{def:gadget}
A \emph{gadget} is a triple $(F;u,v)$, where $F$ is a graph and $u\neq v$ are two non-adjacent vertices of $F$, called \emph{terminals}, such that each terminal has exactly one neighbor in $F$.
We denote these neighbors by $a_u$ and $a_v$, and we require $a_u\neq a_v$.
We write $I(F)=V(F)\setminus\{u,v\}$ for the set of \emph{internal} vertices.
For a graph $H$ and a gadget $F$, the graph $H^F$ is obtained by fixing an orientation $x\to y$ of every edge $xy$ of $H$ and replacing this edge by a copy of $F$ in which $u$ and $v$ are identified with $x$ and $y$, respectively.
The internal vertices of different copies are disjoint.
\end{definition}

For a general gadget the type of a set (Definition~\ref{def:type}) distinguishes $u$ from $v$, so it depends on this orientation.
Both gadgets used in this paper, $R$ and the paths $P_N$, have an automorphism exchanging $u$ and $v$, so for them the orientation does not matter.

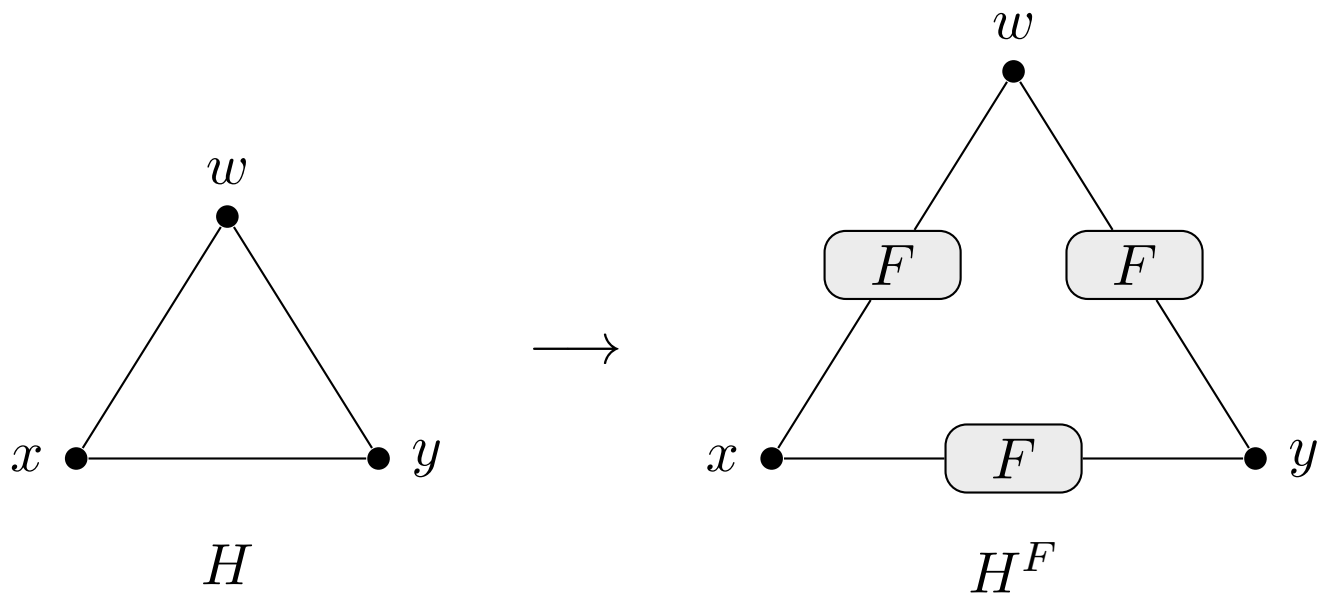
\begin{figure}[ht]
  \centering
  \begin{tikzpicture}[v/.style={circle,fill,inner sep=1.5pt},g/.style={draw,rounded corners=4pt,fill=gray!15,minimum width=0.9cm,minimum height=0.45cm,inner sep=1pt},x=1cm,y=1cm]
    \node[v,label=left:$x$] (x) at (0,0) {}; \node[v,label=right:$y$] (y) at (2,0) {}; \node[v,label=above:$w$] (w) at (1,1.6) {};
    \draw (x)--(y)--(w)--(x);
    \node at (1,-0.7) {$H$};
    \node at (3.3,0.7) {$\longrightarrow$};
    \begin{scope}[xshift=4.6cm,x=1.6cm,y=1.6cm]
      \node[v,label=left:$x$] (X) at (0,0) {}; \node[v,label=right:$y$] (Y) at (2,0) {}; \node[v,label=above:$w$] (W) at (1,1.6) {};
      \node[g] (f1) at (1,0) {$F$}; \node[g] (f2) at (1.5,0.8) {$F$}; \node[g] (f3) at (0.5,0.8) {$F$};
      \draw (X)--(f1)--(Y); \draw (Y)--(f2)--(W); \draw (W)--(f3)--(X);
      \node at (1,-0.45) {$H^F$};
    \end{scope}
  \end{tikzpicture}
  \caption{The graph $H^F$: each edge of $H$ is replaced by a copy of the gadget $F$.}\label{fig:HF}
\end{figure}

Every vertex $t$ of $H$ is adjacent in $H^F$ only to internal vertices of copies of $F$:
its neighbors are exactly the vertices $a_t$ of the copies at $t$, one for each edge of $H$ at $t$.
In particular, the degree of $t$ in $H^F$ equals its degree in $H$ (see Figure~\ref{fig:HF}).
For $N\ge 2$ we denote by $P_N$ the gadget formed by a path $u\,x_1\cdots x_N\,v$ with terminals $u$ and $v$.
Then $a_u=x_1$, $a_v=x_N$, and $H^{P_N}=H^{(N)}$.

\begin{definition}\label{def:type}
Let $(F;u,v)$ be a gadget, let $\varepsilon_u,\varepsilon_v\in\{0,1\}$ and let $J\subseteq I(F)$.
Put $S=J\cup\{t\in\{u,v\}:\varepsilon_t=1\}$.
We say that $J$ is \emph{locally admissible} if
\begin{enumerate}[label=(L\arabic*)]
  \item every vertex of $I(F)\setminus J$ has a neighbor in $S$, and
  \item every $x\in J$ has a private neighbor with respect to $S$ in $F$.
\end{enumerate}
In (L2) a terminal $t\notin S$ counts as a private neighbor of $a_t$, since $a_t$ is its only neighbor in $F$.
This is the only way in which a terminal can be a private neighbor of a vertex of $J$:
a terminal in $S$ is private for no vertex of $J$, and the only vertex of $J$ adjacent to $t$ is $a_t$.
If $a_t\in J$ has a neighbor in $S$ and $t$ is its only private neighbor in $F$, then we say that $a_t$ \emph{uses} $t$.
If $a_t\in J$ satisfies (L2) but does not use $t$, then $a_t$ has a private neighbor in $I(F)$ (possibly $a_t$ itself), and
in the proof of Lemma~\ref{lem:decomp} we will see that it keeps this private neighbor whatever happens outside $F$.

The \emph{type} of $J$ is the vector $\sigma=(\varepsilon_u,\varepsilon_v;s_u,s_v;r_u,r_v;p_u,p_v)$, where for $t\in\{u,v\}$:
\begin{itemize}
  \item $s_t=1$ if and only if $a_t\in J$,
  \item $r_t=1$ if and only if $a_t$ uses $t$,
  \item $p_t=1$ if and only if $\varepsilon_t=1$, $a_t\notin J$, and $a_t$ has no neighbor in $J$.
\end{itemize}
If we drop condition (L1), then we speak of \emph{weakly admissible} sets.
We denote by $\tau_F(\sigma)$ the maximum of $|J|$ over all locally admissible sets $J$ of type $\sigma$, and
we put $\tau_F(\sigma)=-\infty$ if there is no such set.
The value $\tau^w_F(\sigma)$ is defined in the same way for weakly admissible sets.
Every locally admissible set is weakly admissible, so $\tau_F\le\tau^w_F$.
\end{definition}

So $s_t$ records whether $t$ receives a neighbor from the gadget, $r_t$ records whether the gadget needs $t$ to have exactly one neighbor in the solution, and
$p_t$ records whether the gadget gives a private neighbor to $t$.

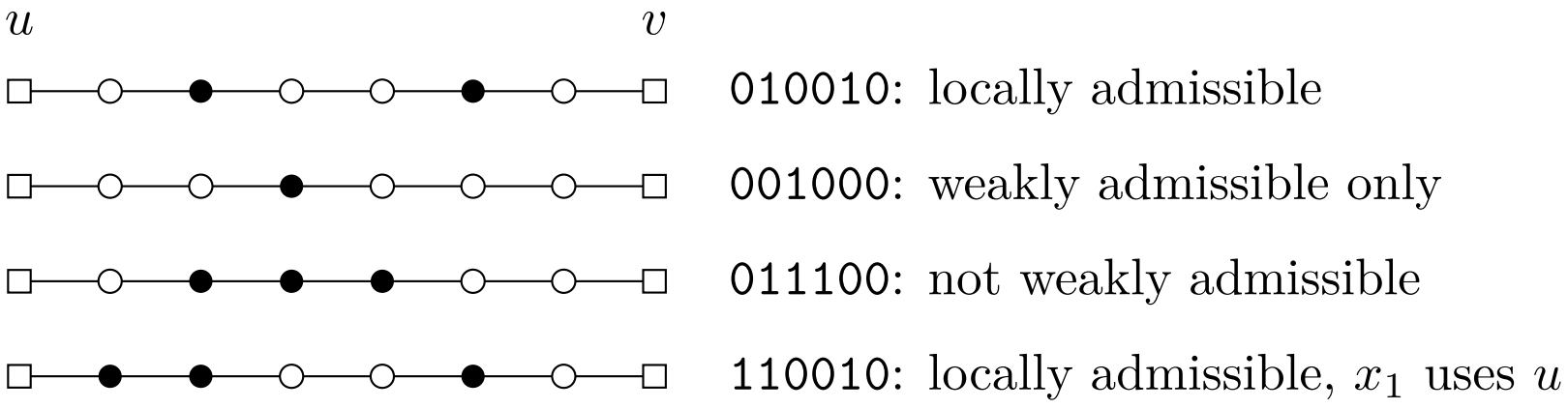
\begin{figure}[ht]
  \centering
  \begin{tikzpicture}[x=0.62cm,y=0.62cm]
    \wordpath{0cm}{outT}{0,1,0,0,1,0}{outT}{7}
    \wordpath{-0.65cm}{outT}{0,0,1,0,0,0}{outT}{7}
    \wordpath{-1.3cm}{outT}{0,1,1,1,0,0}{outT}{7}
    \wordpath{-1.95cm}{outT}{1,1,0,0,1,0}{outT}{7}
    \node[anchor=west,font=\small] at (7.6,0) {$\word{010010}$: locally admissible};
    \node[anchor=west,font=\small] at (7.6,-1.05) {$\word{001000}$: weakly admissible only};
    \node[anchor=west,font=\small] at (7.6,-2.1) {$\word{011100}$: not weakly admissible};
    \node[anchor=west,font=\small] at (7.6,-3.15) {$\word{110010}$: locally admissible, $x_1$ uses $u$};
    \node[font=\small] at (0,0.75) {$u$}; \node[font=\small] at (7,0.75) {$v$};
  \end{tikzpicture}
  \caption{The four sets of Example~\ref{ex:admissible} in the path with six internal vertices.
  Squares are the terminals, both outside the solution; filled circles are the vertices of $J$.}\label{fig:admissible}
\end{figure}

\begin{example}\label{ex:admissible}
Let $F$ be the path $u\,x_1\cdots x_6\,v$ with terminals $u$ and $v$, and let $\varepsilon_u=\varepsilon_v=0$.
We describe $J$ by the word $w_1\cdots w_6$ with $w_i=\word{1}$ if and only if $x_i\in J$ (Figure~\ref{fig:admissible}).
The set $\word{010010}$ is locally admissible: every vertex outside $J$ has a neighbor in $J$, and $x_2$ and $x_5$ are their own private neighbors.
The set $\word{001000}$ is weakly admissible but not locally admissible, because $x_1$, $x_5$, and $x_6$ have no neighbor in $S=J$.
The set $\word{011100}$ is not weakly admissible, because both neighbors of $x_3$ are in $J$, so $x_3$ has no private neighbor.
Finally, $\word{110010}$ is locally admissible, and $x_1$ uses $u$: it has the neighbor $x_2$ in $J$, and $u$ is its only private neighbor.
Its type has $s_u=r_u=1$, $p_u=0$, and $s_v=r_v=p_v=0$.
\end{example}

\begin{lemma}[Decomposition]\label{lem:decomp}
Let $H$ be a graph, $F$ a gadget, and $G=H^F$.
For each edge $e$ of $H$ let $I_e$ be the set of internal vertices of its copy $F_e$.
Let $D\subseteq V(G)$ and $X=D\cap V(H)$.
For $t\in V(H)$ let $c_t$, $q_t$, and $\pi_t$ be the numbers of copies at $t$ with $s_t=1$, $r_t=1$, and $p_t=1$, respectively.
Consider the following three conditions at a vertex $t\in V(H)$.
\begin{itemize}
  \item[(T1)] \emph{Privacy of a terminal in $D$:} if $t\in X$, then $c_t=0$ or $\pi_t\ge 1$.
  \item[(T2)] \emph{Domination of a terminal outside $D$:} if $t\notin X$, then $c_t\ge 1$.
  \item[(T3)] \emph{Requirement of the copies:} if $t\notin X$ and $q_t\ge 1$, then $c_t=1$.
\end{itemize}
\begin{enumerate}[label=(\alph*)]
  \item $D$ is a minimal dominating set of $G$ if and only if every $D\cap I_e$ is locally admissible for the statuses of the ends of $e$, and
    (T1), (T2), and (T3) hold at every $t\in V(H)$.
  \item $D$ is irredundant if and only if every $D\cap I_e$ is weakly admissible for the statuses of the ends of $e$, and (T1) and (T3) hold at every $t\in V(H)$.
  \item Consequently
    \[
      \Gamma(G)=\max\Bigl(|X|+\sum_{e\in E(H)}\tau_F(\sigma_e)\Bigr), \qquad
      \IR(G)=\max\Bigl(|X|+\sum_{e\in E(H)}\tau^w_F(\sigma_e)\Bigr).
    \]
    In the first formula the maximum is taken over all $X\subseteq V(H)$ and all families $(\sigma_e)_{e\in E(H)}$ of types such that $\sigma_e$ has the statuses of the ends of $e$ given by $X$ and the numbers $c_t,q_t,\pi_t$ computed from the family satisfy (T1), (T2), and
    (T3); in the second formula (T2) is omitted.
    A type that is not realized by any admissible set contributes $-\infty$, so only realizable families matter.
\end{enumerate}
\end{lemma}

\begin{proof}
Since the neighbors of $t\in V(H)$ are the vertices $a_t$ of the copies at $t$, we have $c_t=|N_G(t)\cap D|$.
We first characterize irredundance, which gives (b), and then add domination, which gives (a).

\emph{Private neighbors of internal vertices.} Let $x\in D\cap I_e$.
Then $N_G[x]\subseteq V(F_e)$, so the vertices of $\pn(x,D)$ that are internal vertices of $F_e$ are exactly the private neighbors of $x$ with respect to $D\cap V(F_e)$ in $F_e$.
The only other possible private neighbor is a terminal $t\notin D$ adjacent to $x$, that is, $x=a_t$.
Such a terminal is private for $x$ if and only if $N_G(t)\cap D=\{x\}$, that is, $c_t=1$.
Hence every $x\in D\cap I_e$ has a private neighbor in $G$ if and only if (L2) holds in every copy and, whenever $a_t$ uses $t$ (so that $t$ is its only candidate), $c_t=1$.
The latter is (T3).

\emph{Private neighbors of vertices of $H$.} Let $t\in X$.
Then $t\in\pn(t,D)$ if and only if $c_t=0$.
Every other neighbor of $t$ is $a_t$ in some copy, and
$a_t\in\pn(t,D)$ if and only if $a_t\notin D$ and $N_G(a_t)\cap D=\{t\}$, that is, $p_t=1$ for this copy.
So $t$ has a private neighbor if and only if (T1) holds.
This proves (b).

\emph{Domination.} The vertices of $G$ are the vertices of $H$ and the internal vertices of the copies.
An internal vertex of $F_e$ outside $D$ is dominated if and only if it has a neighbor in $D\cap V(F_e)$, which is (L1) for this copy.
A vertex $t\in V(H)\setminus X$ is dominated if and only if $c_t\ge1$, which is (T2).
Together with (b) and Proposition~\ref{prop:basic}(a), this proves (a).

For (c), the conditions on $D\cap I_e$ in (a) and (b) depend only on its type, and the conditions (T1)--(T3) depend only on $X$ and the types.
Therefore each $D\cap I_e$ can be replaced by a set of maximum size with the same type, and
conversely every family of realizable types satisfying the vertex conditions is realized by some set $D$.
\end{proof}

\begin{figure}[ht]
  \centering
  \begin{tikzpicture}[x=0.62cm,y=0.62cm]
    \draw (0,0)--(10,0);
    \node[inT,label=below:$x$] at (0,0) {};
    \foreach \i/\s in {1/outV,2/outV,3/inV,4/inV,6/inV,7/outV,8/inV,9/outV} {\node[\s] at (\i,0) {};}
    \node[outT,label=below:$y$] at (5,0) {};
    \node[outT,label=below:$z$] at (10,0) {};
    \draw[decorate,decoration={brace,amplitude=4pt}] (0.8,0.35)--(4.2,0.35) node[midway,above=4pt,font=\small] {$\word{1100}$ read from $y$};
    \draw[decorate,decoration={brace,amplitude=4pt}] (5.8,0.35)--(9.2,0.35) node[midway,above=4pt,font=\small] {$\word{1010}$ read from $y$};
  \end{tikzpicture}
  \caption{Example~\ref{ex:T3}: both copies give $y$ a neighbor in $D$, so $c_y=2$, while the left copy requires $c_y=1$.}\label{fig:T3}
\end{figure}
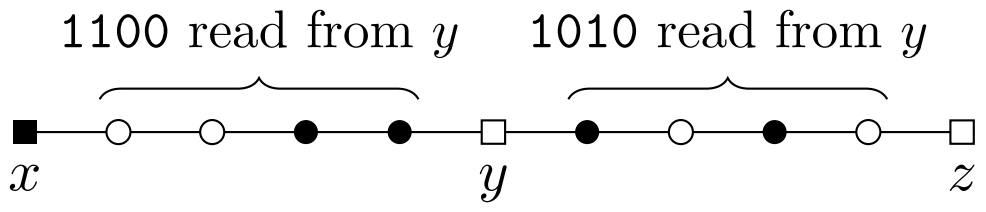

\begin{example}\label{ex:T3}
This example shows how (T3) couples the copies at a vertex outside $D$.
Let $H$ be the path $x\,y\,z$, let $F=P_4$ be the path with four internal vertices, and
let $D$ be the set in Figure~\ref{fig:T3}, with $x\in D$ and $y,z\notin D$.
The copy at $xy$ has the word $\word{1100}$ read from $y$, so
its vertex $a_y$ is in $D$ and uses $y$: its other neighbor is in $D$, and $y$ is its only candidate private neighbor.
Hence $q_y=1$.
The copy at $yz$ has the word $\word{1010}$ read from $y$, so its own vertex $a_y$ is in $D$ as well, and $c_y=2$.
Each copy is weakly admissible and (T1) holds at $x$, but (T3) fails at $y$, and indeed $D$ is not irredundant.
If we replace the word on $yz$ by $\word{0110}$, then $c_y=1$ and (T3) holds.
\end{example}

\section{Upper irredundance on subcubic planar graphs}\label{sec:IR}

\UIR{} is \NP{}-hard in general \cite{FFHJ94}.
Bazgan, Brankovic, Casel, and Fernau proved that it is \NP{}-hard on planar cubic graphs \cite[Theorem~2]{BBCF16}, see also \cite{BBCF20}.
In this section, we give a short self-contained proof of a related statement, because it provides an explicit formula and uses only one small gadget.

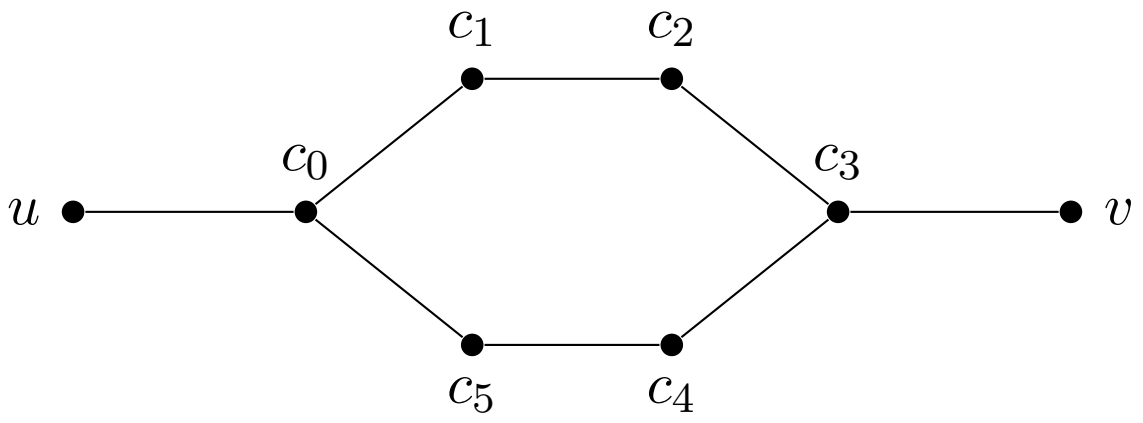
\begin{figure}[ht]
  \centering
  \begin{tikzpicture}[v/.style={circle,fill,inner sep=1.5pt},x=1.1cm,y=1.1cm]
    \node[v,label=left:$u$] (u) at (-1.4,0) {};
    \node[v,label=above:$c_0$] (c0) at (0,0) {};
    \node[v,label=above:$c_1$] (c1) at (1,0.8) {};
    \node[v,label=above:$c_2$] (c2) at (2.2,0.8) {};
    \node[v,label=above:$c_3$] (c3) at (3.2,0) {};
    \node[v,label=below:$c_4$] (c4) at (2.2,-0.8) {};
    \node[v,label=below:$c_5$] (c5) at (1,-0.8) {};
    \node[v,label=right:$v$] (v) at (4.6,0) {};
    \draw (u)--(c0)--(c1)--(c2)--(c3)--(c4)--(c5)--(c0); \draw (c3)--(v);
  \end{tikzpicture}
  \caption{The gadget $R$.}\label{fig:R}
\end{figure}

Let $R$ be the gadget used in \cite[Theorem~4]{BBCJ16} for \UDS{} on cubic graphs (see also \cite{BBC18}).
Its internal vertices $c_0,\dots,c_5$ form a cycle $c_0c_1c_2c_3c_4c_5c_0$, and $a_u=c_0$, $a_v=c_3$ (Figure~\ref{fig:R}).
For a graph $G$ we write $G'=G^R$.
Since $R$ has an automorphism exchanging $u$ and $v$, the orientation does not matter.
If $G$ is planar and $\Delta(G)\le 3$, then $G'$ is planar and subcubic, and $|E(G')|=8|E(G)|$.

\begin{lemma}\label{lem:R}
Let $S$ be an irredundant set of $G'$ and let $A=S\cap I(R_e)$ for a copy $R_e$ of $R$ with terminals $u,v$.
Then $|A|\le 3$.
If moreover $u,v\in S$, then $|A|\le 2$.
\end{lemma}

\begin{proof}
Let $C=\{c_0,\dots,c_5\}$ and $B=C\setminus A$.
A vertex $a\in A$ with a neighbor in $S$ is not its own private neighbor.
So its private neighbor is either a vertex $b\in B$ adjacent to $a$ such that no other neighbor of $b$ is in $S$, or the terminal attached to $a$ if this terminal is not in $S$.
Only $c_0$ and $c_3$ have a terminal attached.
We say that $a\in A$ is \emph{crowded} if it has a neighbor in $A$ on the cycle.

Suppose that $|A|\ge 4$.
If $|A|=6$, then all six vertices are crowded and only the two terminals can be private neighbors, which is impossible.
If $|A|=5$, then the vertex of $B$ has two neighbors in $A$, so it is private for no vertex, and five crowded vertices cannot use two terminals.
Let $|A|=4$ and $B=\{b_1,b_2\}$.
If $b_1b_2$ is an edge, then $A$ induces a path $a_1a_2a_3a_4$ on the cycle.
Both neighbors of $a_2$ and both neighbors of $a_3$ on the cycle are in $A$, so $a_2$ and $a_3$ must both use terminals.
This is impossible, because $a_2$ and $a_3$ are adjacent while $c_0$ and $c_3$ are at distance $3$.
If $b_1b_2$ is not an edge, then each $b_i$ has two neighbors in $A$ and is private for no vertex.
Now $A$ contains at least three crowded vertices and all of them must use terminals, which is again impossible.
Hence $|A|\le 3$.

Now let $u,v\in S$.
Then no terminal can be a private neighbor, and $c_0$ and $c_3$ have a neighbor in $S$ whenever they are in $A$.
Suppose that $|A|=3$.
If $A$ is independent, then $A=\{c_0,c_2,c_4\}$ or $A=\{c_1,c_3,c_5\}$.
So $A$ contains $c_0$ or $c_3$, each cycle neighbor of this vertex has two neighbors in $A$, and this vertex has no private neighbor.
If $A$ induces a path $a_1a_2a_3$ on the cycle, then $a_2$ has no private neighbor.
Otherwise $A$ consists of an edge of the cycle and a vertex at distance $2$ from it.
Using the reflection $c_k\mapsto c_{-k}$, which fixes $c_0$ and $c_3$, we may assume that $A=\{c_i,c_{i+1},c_{i+3}\}$ with indices modulo $6$.
Then $c_{i+2}$ is adjacent to both $c_{i+1}$ and $c_{i+3}$, so $c_{i+1}$ has no private neighbor.
In every case we have a contradiction, so $|A|\le 2$.
\end{proof}

\begin{theorem}\label{thm:IR}
For every graph $G$ with $m$ edges, $\IR(G')=\alpha(G')=\alpha(G)+3m$.
In particular, \UIR{} is \NP{}-hard on subcubic planar graphs.
\end{theorem}

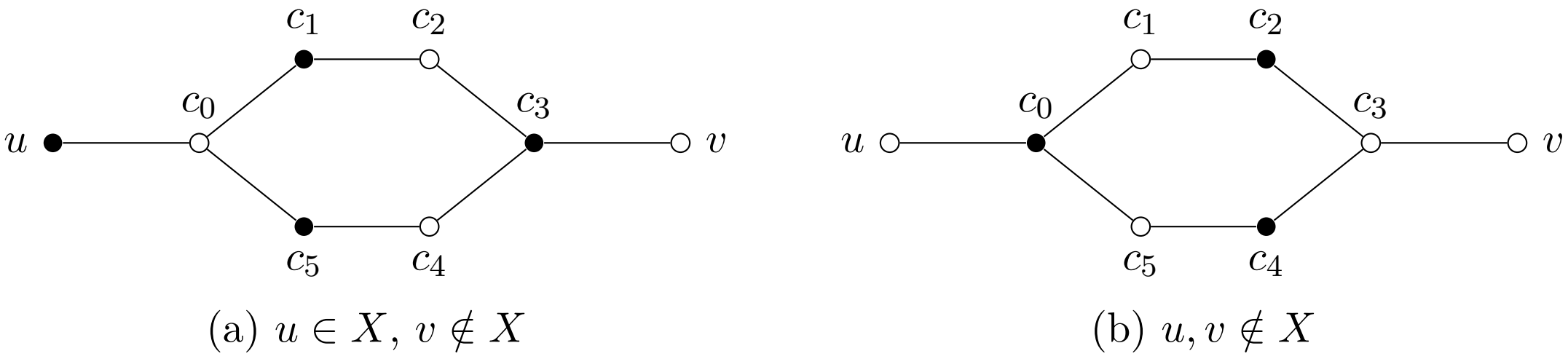
\begin{figure}[ht]
  \centering
  \begin{tikzpicture}[b/.style={circle,fill,inner sep=1.7pt},w/.style={circle,draw,fill=white,inner sep=1.7pt},x=0.95cm,y=0.95cm]
    \newcommand{\Rgadget}[8]{
      \node[#1,label=left:$u$] (u) at (-1.4,0) {};
      \node[#2,label=above:$c_0$] (c0) at (0,0) {};
      \node[#3,label=above:$c_1$] (c1) at (1,0.8) {};
      \node[#4,label=above:$c_2$] (c2) at (2.2,0.8) {};
      \node[#5,label=above:$c_3$] (c3) at (3.2,0) {};
      \node[#6,label=below:$c_4$] (c4) at (2.2,-0.8) {};
      \node[#7,label=below:$c_5$] (c5) at (1,-0.8) {};
      \node[#8,label=right:$v$] (v) at (4.6,0) {};
      \draw (u)--(c0)--(c1)--(c2)--(c3)--(c4)--(c5)--(c0); \draw (c3)--(v);}
    \Rgadget{b}{w}{b}{w}{b}{w}{b}{w}
    \node at (1.6,-1.8) {(a) $u\in X$, $v\notin X$};
    \begin{scope}[xshift=7.6cm]
      \Rgadget{w}{b}{w}{b}{w}{b}{w}{w}
      \node at (1.6,-1.8) {(b) $u,v\notin X$};
    \end{scope}
  \end{tikzpicture}
  \caption{The two local choices in the proof of Theorem~\ref{thm:IR}.
  Black vertices belong to the independent set.}\label{fig:Rwitness}
\end{figure}

\begin{proof}
Let $X$ be an independent set of $G$.
For every edge $e=xy$ of $G$ with $x\in X$, and hence $y\notin X$, we orient $e$ so that $x$ is the terminal $u$ and we add $c_1,c_3,c_5$ of $R_e$.
For every edge with both ends outside $X$ we add $c_0,c_2,c_4$ (see Figure~\ref{fig:Rwitness}).
The resulting set is independent in $G'$, since $c_0$ is never added on an edge whose end $u$ is in $X$.
Therefore $\IR(G')\ge\alpha(G')\ge|X|+3m$.

Conversely, let $S$ be irredundant in $G'$ and $X=S\cap V(G)$.
By Lemma~\ref{lem:R}, every copy contributes at most $3$ vertices to $S$, and a copy whose two terminals lie in $X$ contributes at most~$2$.
Hence $|S|\le|X|+3m-|E(G[X])|$.
Choose one end of every edge of $G[X]$, and let $Y$ be the set of chosen ends.
Then $Y$ is a vertex cover of $G[X]$ with $|Y|\le|E(G[X])|$, so $X\setminus Y$ is an independent set of $G$ of size at least $|X|-|E(G[X])|\ge|S|-3m$.
Hence $\IR(G')\le\alpha(G)+3m$, and by Proposition~\ref{prop:basic}(c) all these numbers are equal.

For the hardness, let $G$ be a planar graph with $\Delta(G)\le3$ and $t$ an integer.
The graph $G'$ is constructed in polynomial time, it is planar and subcubic, and $\alpha(G)\ge t$ if and only if $\IR(G')\ge t+3m$.
Since \MIS{} is \NP{}-hard on planar graphs of maximum degree $3$ \cite{GJS76}, so is \UIR{} on subcubic planar graphs.
\end{proof}

\section{Paths with \texorpdfstring{$4j$}{4j} internal vertices}\label{sec:paths}

In this section, we fix $N\ge 2$ and study the gadget $P_N$, that is, the path $u\,x_1\cdots x_N\,v$.
We put $x_0=u$ and $x_{N+1}=v$.
Let $\varepsilon_u,\varepsilon_v\in\{0,1\}$, let $J\subseteq\{x_1,\dots,x_N\}$ and let $S$ be as in Definition~\ref{def:type}.

\subsection{End classes}

The four entries $(\varepsilon_u,s_u,r_u,p_u)$ of a type that refer to $u$ can take only six values.
We call them the \emph{classes} of $J$ at $u$ and denote them by $\cl{A},\dots,\cl{F}$ as in Table~\ref{tab:classes}.
The classes at $v$ are defined in the same way, with $x_N$ and $x_{N-1}$ in place of $x_1$ and $x_2$.

\begin{table}[ht]
  \centering
  \begin{tblr}{colspec={c c c X[l] c c},row{1}={font=\bfseries},hline{1,Z}={0.08em},hline{2}={0.05em},vline{2,4}={0.4pt}}
    class & $\varepsilon_u$ & $(s_u,r_u,p_u)$ & condition on $J$ & $\gamma$ & $\theta$ \\
    $\cl{A}$ & $0$ & $(0,0,0)$ & $x_1\notin J$ & $1$ & $0$ \\
    $\cl{B}$ & $0$ & $(1,0,0)$ & $x_1\in J$, $x_2\notin J$ & $0$ & $1$ \\
    $\cl{C}$ & $0$ & $(1,1,0)$ & $x_1\in J$, $x_2\in J$ & $0$ & $0$ \\
    $\cl{D}$ & $1$ & $(1,0,0)$ & $x_1\in J$ & $0$ & $2$ \\
    $\cl{E}$ & $1$ & $(0,0,1)$ & $x_1\notin J$, $x_2\notin J$ & $2$ & $0$ \\
    $\cl{F}$ & $1$ & $(0,0,0)$ & $x_1\notin J$, $x_2\in J$ & $1$ & $1$ \\
  \end{tblr}
  \caption{The six classes at the terminal $u$ of $P_N$.
  The numbers $\gamma$ and $\theta$ are lower bounds on the first two gaps of $J$ (Lemma~\ref{lem:gapbounds}).}\label{tab:classes}
\end{table}

\begin{lemma}\label{lem:classes}
Let $J$ be weakly admissible.
Then $(\varepsilon_u,s_u,r_u,p_u)$ is one of the six vectors in Table~\ref{tab:classes}, and
it is determined by $\varepsilon_u$ and by the condition on $J$ in the same row.
\end{lemma}

\begin{proof}
By definition, $s_u=1$ if and only if $x_1\in J$.
Let $\varepsilon_u=1$.
Then $u\in S$, so $u$ is not a private neighbor and $r_u=0$.
The only possible neighbor of $x_1$ in $J$ is $x_2$, so $p_u=1$ if and only if $x_1,x_2\notin J$.
This gives the rows $\cl{D}$, $\cl{E}$, and $\cl{F}$.

Let $\varepsilon_u=0$.
Then $p_u=0$.
If $x_1\notin J$, then also $r_u=0$, and we are in row $\cl{A}$.
Let $x_1\in J$.
If $x_2\notin J$, then $x_1$ has no neighbor in $S$, so $x_1\in\pn(x_1,S)$ and $x_1$ does not use $u$.
If $x_2\in J$, then $x_1$ has a neighbor in $S$, so $x_1\notin\pn(x_1,S)$, and $x_2\notin\pn(x_1,S)$ since $x_2\in S$.
The vertex $u$ is not in $S$ and its only neighbor is $x_1$, so $\pn(x_1,S)=\{u\}$ and $x_1$ uses $u$.
This gives the rows $\cl{B}$ and~$\cl{C}$.
\end{proof}

By Lemma~\ref{lem:classes} a type of $P_N$ is the same as a pair $(a,b)$ of classes, $a$ at $u$ and $b$ at $v$, and
we write $\tau_N(a,b)$ and $\tau^w_N(a,b)$ for the corresponding values of $\tau_{P_N}$ and $\tau^w_{P_N}$.
Reversing the path exchanges the roles of $u$ and $v$, so
\begin{equation}\label{eq:sym}
  \tau_N(a,b)=\tau_N(b,a),\qquad \tau^w_N(a,b)=\tau^w_N(b,a).
\end{equation}

\subsection{Gaps}\label{sec:gaps}

Let $J=\{x_{i_1},\dots,x_{i_k}\}$ with $k\ge 1$ and $i_1<\dots<i_k$.
The \emph{gaps} of $J$ are the numbers
\[
  g_0=i_1-1, \qquad
  g_t=i_{t+1}-i_t-1\ \ (1\le t\le k-1), \qquad
  g_k=N-i_k.
\]
So $g_t$ is the number of vertices outside $J$ between two consecutive vertices of $J$, and
$g_0$ and $g_k$ count the vertices outside $J$ at the two ends of the path.
Clearly
\begin{equation}\label{eq:count}
  N=k+\sum_{t=0}^{k}g_t .
\end{equation}
For the vertex $x_{i_t}$ we define its \emph{left value} $\ell_t$ and its \emph{right value} $\rho_t$ by $\ell_t=g_{t-1}$ for $t\ge 2$ and $\rho_t=g_t$ for $t\le k-1$, and at the two ends by
\[
  \ell_1=\begin{cases}2,&\varepsilon_u=0,\\ \min(g_0,2),&\varepsilon_u=1,\end{cases}\qquad \rho_k=\begin{cases}2,&\varepsilon_v=0,\\ \min(g_k,2),&\varepsilon_v=1.\end{cases}
\]

\begin{lemma}[Gap lemma]\label{lem:gap}
Let $k\ge 1$.
\begin{enumerate}[label=(\alph*)]
  \item $J$ is weakly admissible if and only if $\ell_t+\rho_t\ge 2$ for every $t\in\{1,\dots,k\}$.
  \item $J$ satisfies (L1) if and only if $g_t\le 2$ for $1\le t\le k-1$, $g_0\le 1+\varepsilon_u$, and $g_k\le 1+\varepsilon_v$.
\end{enumerate}
\end{lemma}

\begin{proof}
(a) Let $x=x_i$ with $i=i_t$.
Its private neighbors with respect to $S$ lie in $\{x_{i-1},x,x_{i+1}\}$.
Put $\ell=\min(\ell_t,2)$ and $\rho=\min(\rho_t,2)$.
We show that
\begin{equation}\label{eq:leftvalue}
  x_{i-1}\notin S \iff \ell\ge 1, \qquad x_{i-1}\in\pn(x,S)\iff \ell=2,
\end{equation}
where for $i=1$ the vertex $x_0=u$ may be a private neighbor of $x_1$ as in (L2).
Let $t\ge 2$.
Then $x_{i-1}\in S$ if and only if $g_{t-1}=0$.
If $g_{t-1}=1$, then $x_{i-1}\notin S$ but its other neighbor $x_{i-2}=x_{i_{t-1}}$ is in $S$, so $x_{i-1}$ is not private.
If $g_{t-1}\ge 2$, then $x_{i-1}$ and its other neighbor $x_{i-2}$ are both outside $S$, so $x_{i-1}$ is private for $x$.
Now let $t=1$.
If $\varepsilon_u=0$, then $\ell=2$ and $x_{i-1}\notin S$.
If $g_0=0$, then $x_{i-1}=u$ and the only neighbor of $u$ is $x_1$, so $u$ is private for $x_1$.
If $g_0\ge 1$, then the other neighbor of $x_{i-1}$ is $x_{i-2}$ or $u$, and it is not in $S$.
If $\varepsilon_u=1$, then $\ell=\min(g_0,2)$.
For $g_0=0$ we have $x_{i-1}=u\in S$.
For $g_0=1$ the vertex $x_{i-1}=x_1$ is outside $S$, but its other neighbor $u$ is in $S$.
For $g_0\ge 2$ the vertices $x_{i-1}$ and $x_{i-2}$ are both outside $S$.
This proves \eqref{eq:leftvalue}, and the same argument applies on the right.

The vertex $x$ is its own private neighbor if and only if $x_{i-1},x_{i+1}\notin S$, that is, $\ell\ge 1$ and $\rho\ge 1$.
Together with \eqref{eq:leftvalue} we obtain that $\pn(x,S)\neq\emptyset$ if and only if $\ell\ge 1$ and $\rho\ge1$, or $\ell=2$, or $\rho=2$.
Since $\ell,\rho\in\{0,1,2\}$, this holds if and only if $\ell+\rho\ge 2$, which is equivalent to $\ell_t+\rho_t\ge 2$.

(b) A vertex outside $J$ between $x_{i_t}$ and $x_{i_{t+1}}$ is adjacent to one of them if and only if it is at distance $1$ from one of them, and
all such vertices have this property if and only if $g_t\le 2$.
The vertices $x_1,\dots,x_{g_0}$ are dominated if and only if $g_0=0$, or $g_0=1$, or $g_0=2$ and $u\in S$.
The same holds at $v$.
\end{proof}

\begin{figure}[ht]
  \centering
  \begin{tikzpicture}[x=0.85cm,y=0.85cm]
    \node[inT,label=below:$u$] (u) at (0,0) {};
    \foreach \i/\s in {1/outV,2/outV,3/inV,4/inV,5/outV,6/outV,7/inV,8/outV,9/inV,10/outV} {\node[\s,label=below:$x_{\i}$] (x\i) at (\i,0) {};}
    \node[outT,label=below:$v$] (v) at (11,0) {};
    \draw (u)--(x1); \foreach \i [evaluate=\i as \j using int(\i+1)] in {1,...,9} {\draw (x\i)--(x\j);} \draw (x10)--(v);
    \draw[decorate,decoration={brace,amplitude=4pt}] (0.8,0.35)--(2.2,0.35) node[midway,above=4pt] {$g_0=2$};
    \draw[decorate,decoration={brace,amplitude=4pt}] (4.8,0.35)--(6.2,0.35) node[midway,above=4pt] {$g_2=2$};
    \node at (3.5,0.75) {$g_1=0$};
    \draw[decorate,decoration={brace,amplitude=3pt}] (7.75,0.35)--(8.25,0.35) node[midway,above=4pt] {$g_3=1$};
    \draw[decorate,decoration={brace,amplitude=3pt}] (9.75,0.35)--(10.25,0.35) node[midway,above=4pt] {$g_4=1$};
  \end{tikzpicture}
  \caption{A set $J=\{x_3,x_4,x_7,x_9\}$ in $P_{10}$ with $\varepsilon_u=1$ and $\varepsilon_v=0$; black vertices are in $S$.
  Here $\ell_1=\min(g_0,2)=2$ and $\rho_4=2$.
  The class of $J$ is $\cl{E}$ at $u$ and $\cl{A}$ at $v$, and $J$ is locally admissible by Lemma~\ref{lem:gap}.}\label{fig:gaps}
\end{figure}
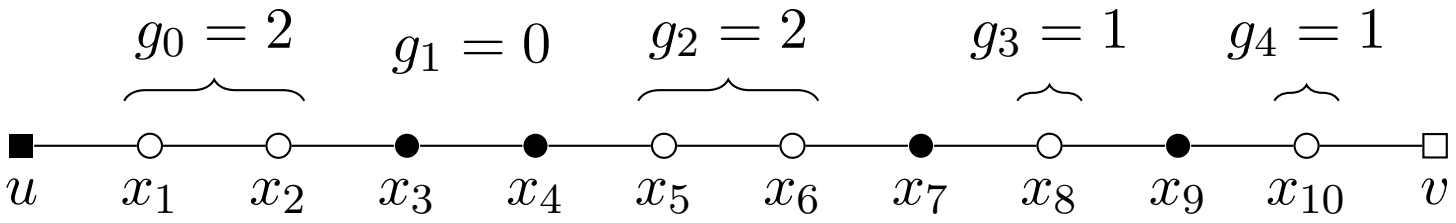

Figure~\ref{fig:gaps} illustrates the gaps and the values $\ell_t$ and $\rho_t$.

\begin{lemma}\label{lem:gapbounds}
Let $J$ be weakly admissible with $k\ge 1$, of class $a$ at $u$ and $b$ at $v$, and
let $\gamma(\cdot)$ and $\theta(\cdot)$ be as in Table~\ref{tab:classes}.
Then $g_0\ge\gamma(a)$ and $g_k\ge\gamma(b)$.
If $k\ge 2$, then $g_1\ge \theta(a)$ and $g_{k-1}\ge \theta(b)$.
\end{lemma}

\begin{proof}
We consider the end $u$; the end $v$ is symmetric, with $x_N,x_{N-1}$ in place of $x_1,x_2$ and $g_k,g_{k-1}$ in place of $g_0,g_1$.
The bounds on $g_0$ follow from the conditions in Table~\ref{tab:classes}:
$x_1\notin J$ gives $g_0\ge1$, $x_1\in J$ gives $g_0=0$, and
in rows $\cl{E}$ and $\cl{F}$ we have $g_0\ge 2$ and $g_0=1$, respectively.
Let $k\ge 2$.
In row $\cl{B}$ we have $x_2\notin J$, so $g_1\ge 1$.
In rows $\cl{D}$ and $\cl{F}$ we have $\ell_1=\min(g_0,2)=g_0$, which
is $0$ and $1$, respectively, and Lemma~\ref{lem:gap}(a) for $t=1$ gives $g_1\ge 2-\ell_1$.
In the other rows $\theta(a)=0$.
\end{proof}

\subsection{An upper bound by pairing}

\begin{lemma}\label{lem:pairing}
Let $m\ge 1$ and let $g_1,\dots,g_m$ be non-negative integers such that $g_i+g_{i+1}\ge 2$ for $1\le i\le m-1$, $g_1\ge\theta$, and $g_m\ge\theta'$.
Put $T=\max(\theta,\theta')$ and $U=\max(2,\theta+\theta')$.
Then
\[
  \sum_{i=1}^m g_i\ \ge\ \begin{cases}
    m-1+T, & m \text{ odd}, \\
    m-2+U, & m\text{ even}.
  \end{cases}
\]
\end{lemma}

\begin{proof}
Let $m$ be odd, $m=2r+1$.
Grouping the terms after the first one and before the last one, respectively, gives
\begin{gather*}
  \sum_{i=1}^m g_i=g_1+\sum_{i=1}^{r}(g_{2i}+g_{2i+1})\ge\theta+2r=m-1+\theta, \\
  \sum_{i=1}^m g_i=\sum_{i=1}^{r}(g_{2i-1}+g_{2i})+g_m\ge 2r+\theta'=m-1+\theta'.
\end{gather*}
Let $m$ be even, $m=2r$.
Then
\begin{gather*}
  \sum_{i=1}^m g_i=\sum_{i=1}^{r}(g_{2i-1}+g_{2i})\ge 2r=m, \\
  \sum_{i=1}^m g_i=g_1+\sum_{i=1}^{r-1}(g_{2i}+g_{2i+1})+g_m\ge\theta+2(r-1)+\theta'=m-2+\theta+\theta',
\end{gather*}
where for $m=2$ the middle sum is empty.
In both cases every pair consists of consecutive gaps, so it has sum at least $2$.
\end{proof}

For two classes $a,b$ we put $\mu(a,b)=\gamma(a)+\gamma(b)$,
\[
  \xi(a,b)=\mu(a,b)+\max\bigl(\theta(a),\theta(b)\bigr), \qquad
  \eta(a,b)=\mu(a,b)+\max\bigl(2,\theta(a)+\theta(b)\bigr),
\]
and we define $\omega(a,b)=0$ if $\xi(a,b)\le 2$, $\omega(a,b)=-1$ if $\xi(a,b)\ge 3$ and $\eta(a,b)\le 5$, and $\omega(a,b)=-2$ otherwise.
Table~\ref{tab:omega} lists these numbers.
Each entry is read off from the columns $\gamma$ and $\theta$ of Table~\ref{tab:classes}.
For example, $(\gamma,\theta)$ is $(0,1)$ for $\cl{B}$ and $(0,2)$ for $\cl{D}$, so $\mu(\cl{B},\cl{D})=0$, $\xi(\cl{B},\cl{D})=2$, and $\omega(\cl{B},\cl{D})=0$.
For $\cl{A}$ and $\cl{D}$ we get $\mu=1$, $\xi=3$, and $\eta=1+\max(2,2)=3$, so $\omega(\cl{A},\cl{D})=-1$.
For $\cl{E}$, with $(\gamma,\theta)=(2,0)$, we get $\mu(\cl{E},\cl{E})=4$, $\xi=4$, and $\eta=6$, so $\omega(\cl{E},\cl{E})=-2$;
this is the only entry equal to $-2$.

\begin{table}[ht]
  \centering
  \begin{tblr}{colspec={c|rrrrrr},row{1}={font=\bfseries},hline{1,Z}={0.08em},hline{2}={0.05em}}
    & $\cl{A}$ & $\cl{B}$ & $\cl{C}$ & $\cl{D}$ & $\cl{E}$ & $\cl{F}$ \\
    $\cl{A}$ & $0$ & $0$ & $0$ & $-1$ & $-1$ & $-1$ \\
    $\cl{B}$ & $0$ & $0$ & $0$ & $0$ & $-1$ & $0$ \\
    $\cl{C}$ & $0$ & $0$ & $0$ & $0$ & $0$ & $0$ \\
    $\cl{D}$ & $-1$ & $0$ & $0$ & $0$ & $-1$ & $-1$ \\
    $\cl{E}$ & $-1$ & $-1$ & $0$ & $-1$ & $-2$ & $-1$ \\
    $\cl{F}$ & $-1$ & $0$ & $0$ & $-1$ & $-1$ & $-1$ \\
  \end{tblr}
  \caption{The numbers $\omega(a,b)$.
  Row $a$ is the class at $u$ and column $b$ the class at $v$.
  The table is symmetric.}\label{tab:omega}
\end{table}

\begin{lemma}\label{lem:upper}
Let $j\ge 1$, let $a,b$ be classes and let $J$ be a weakly admissible set in $P_{4j}$ of class $a$ at $u$ and $b$ at $v$.
Then $|J|\le 2j+\omega(a,b)$.
In other words, $\tau^w_{4j}(a,b)\le 2j+\omega(a,b)$.
\end{lemma}

\begin{proof}
Write $\mu=\mu(a,b)$, $\xi=\xi(a,b)$, $\eta=\eta(a,b)$, and $k=|J|$.
First let $k\ge 2$ and $m=k-1$.
The gaps $g_1,\dots,g_m$ satisfy $g_i+g_{i+1}\ge 2$ by Lemma~\ref{lem:gap}(a) applied to $x_{i_2},\dots,x_{i_{k-1}}$, and
they satisfy $g_1\ge \theta(a)$ and $g_m\ge \theta(b)$ by Lemma~\ref{lem:gapbounds}.
By \eqref{eq:count}, Lemma~\ref{lem:gapbounds} and Lemma~\ref{lem:pairing},
\[
  4j-k=g_0+g_k+\sum_{i=1}^m g_i\ \ge\ \begin{cases}
    \mu+k-2+\max(\theta(a),\theta(b)), & k\text{ even}, \\
    \mu+k-3+\max(2,\theta(a)+\theta(b)), & k\text{ odd}.
  \end{cases}
\]
Solving for $k$, we obtain
\begin{equation}\label{eq:kbounds}
  2k\le 4j+2-\xi\quad(k\text{ even}),\qquad 2k\le 4j+3-\eta\quad(k\text{ odd}).
\end{equation}
The numbers $j,k,\xi,\eta$ are integers, and we use the parity of $k$ to round.

Let $k$ be even.
If $\xi\le 2$, then $2k\le 4j+2$, so $k\le 2j+1$, and since $k$ is even, $k\le 2j$.
If $\xi\ge 3$, then $2k\le 4j-1$, so $k\le 2j-1$, and since $k$ is even, $k\le 2j-2$.

Let $k$ be odd.
Since $\eta\ge 2$ always, $2k\le 4j+1$, so $k\le 2j$, and since $k$ is odd, $k\le 2j-1$.
If $\eta\ge 6$, then $2k\le 4j-3$, so $k\le 2j-2$, and since $k$ is odd, $k\le 2j-3$.

Comparing with the definition of $\omega$: if $\xi\le2$, then
$k\le 2j=2j+\omega(a,b)$; if $\xi\ge3$ and $\eta\le5$, then
$k\le 2j-1=2j+\omega(a,b)$; and if $\xi\ge 3$ and $\eta\ge6$, then $k\le 2j-2=2j+\omega(a,b)$.

Now let $k\le 1$.
Since $\omega(a,b)\ge-2$, we have $k\le 1\le 2j+\omega(a,b)$ unless $j=1$ and $\omega(a,b)=-2$.
In this case $\eta(a,b)\ge 6$.
By Table~\ref{tab:classes}, $\gamma\le 2$, with equality only for $\cl{E}$, and $\theta\le2$, with equality only for $\cl{D}$.
If neither class is $\cl{E}$, then $\gamma(a)+\gamma(b)\le2$ and $\eta\le 2+4=6$, with equality only if $\theta(a)=\theta(b)=2$, that is,
$a=b=\cl{D}$; but then $\gamma(a)+\gamma(b)=0$ and $\eta=4$.
If exactly one class is $\cl{E}$, say $a$, then $\theta(a)=0$ and $\eta\le 2+1+\max(2,\theta(b))=5$, since $\gamma(b)\le1$ and $\theta(b)\le 2$.
Thus both classes are $\cl{E}$, and consequently $\eta(\cl{E},\cl{E})=4+2=6$.
If $k=1$, then $g_0\ge\gamma(\cl{E})=2$ and $g_1\ge\gamma(\cl{E})=2$ by Lemma~\ref{lem:gapbounds}, and
\eqref{eq:count} gives $4=N=k+g_0+g_1\ge 1+2+2=5$, which is impossible.
So $k=0=2j+\omega(a,b)$.
\end{proof}

\subsection{Constructions}

We describe a set $J\subseteq\{x_1,\dots,x_N\}$ by the word $w_1\cdots w_N$ over $\{\word{0},\word{1}\}$ with $w_i=\word{1}$ if and only if $x_i\in J$.
For a word $w$ we write $w^j$ for its $j$-fold repetition.

\begin{lemma}\label{lem:constructions}
Let $j\ge 1$.
Each of the following words describes a locally admissible set of size $2j$ in $P_{4j}$, with the given terminal statuses and classes.
\begin{center}
  \begin{tblr}{colspec={l c c},hline{1,Z}={0.08em},hline{2}={0.05em},row{1}={font=\bfseries}}
    word & $(\varepsilon_u,\varepsilon_v)$ & classes $(a,b)$ \\
    $(\word{0110})^j$ & $(0,0)$ & $(\cl{A},\cl{A})$ \\
    $(\word{0110})^{j-1}\,\word{0101}$ & $(0,0)$ & $(\cl{A},\cl{B})$ \\
    $(\word{1001})^j$ & $(0,0)$ & $(\cl{B},\cl{B})$ \\
    $(\word{1010})^j$ & $(0,1)$ & $(\cl{B},\cl{F})$ \\
    $(\word{1100})^j$ & $(0,1)$ & $(\cl{C},\cl{E})$ \\
    $(\word{1001})^j$ & $(1,1)$ & $(\cl{D},\cl{D})$ \\
  \end{tblr}
\end{center}
\end{lemma}

\begin{proof}
Each word has $2j$ letters $\word{1}$, so $|J|=2j=k$.
The classes follow from the first two and the last two letters by Table~\ref{tab:classes}.
For instance, $(\word{1100})^j$ starts with $\word{11}$ and ends with $\word{00}$, which
gives $\cl{C}$ at $u$ for $\varepsilon_u=0$ and $\cl{E}$ at $v$ for $\varepsilon_v=1$.
The following table lists the gaps $g_0;g_1,\dots,g_{k-1};g_k$ and the end values $\ell_1$ and $\rho_k$.
\begin{center}
  \small
  \begin{tblr}{width=\linewidth,colspec={l X[l] c c},hline{1,Z}={0.08em},hline{2}={0.05em},row{1}={font=\bfseries}}
    word & gaps $g_0;\,g_1,\dots,g_{k-1};\,g_k$ & $\ell_1$, $\ell_1+g_1$ & $\rho_k$, $g_{k-1}+\rho_k$ \\
    $(\word{0110})^j$ & $1;\,0,2,0,\dots,2,0;\,1$ & $2$, $2$ & $2$, $2$ \\
    $(\word{0110})^{j-1}\word{0101}$ & $1;\,0,2,\dots,0,2,1;\,0$ & $2$, $\ge2$ & $2$, $3$ \\
    $(\word{1001})^j$, $\varepsilon=(0,0)$ & $0;\,2,0,2,\dots,0,2;\,0$ & $2$, $4$ & $2$, $4$ \\
    $(\word{1010})^j$ & $0;\,1,1,\dots,1;\,1$ & $2$, $3$ & $1$, $2$ \\
    $(\word{1100})^j$ & $0;\,0,2,0,\dots,2,0;\,2$ & $2$, $2$ & $2$, $2$ \\
    $(\word{1001})^j$, $\varepsilon=(1,1)$ & $0;\,2,0,2,\dots,0,2;\,0$ & $0$, $2$ & $0$, $2$ \\
  \end{tblr}
\end{center}
For $j=1$ the second word is $\word{0101}$ with gaps $1;\,1;\,0$, and $\ell_1+g_1=3$, $g_1+\rho_k=3$.
In every case two consecutive inner gaps have sum $2$ or $3$, and
since $k=2j\ge 2$, the two end conditions of Lemma~\ref{lem:gap}(a) are the ones in the table.
So all these sets are weakly admissible.
All inner gaps are at most $2$, and $g_0,g_k\le 1$ except for $g_k=2$ in $(\word{1100})^j$, where $\varepsilon_v=1$.
By Lemma~\ref{lem:gap}(b) all sets are locally admissible.
\end{proof}

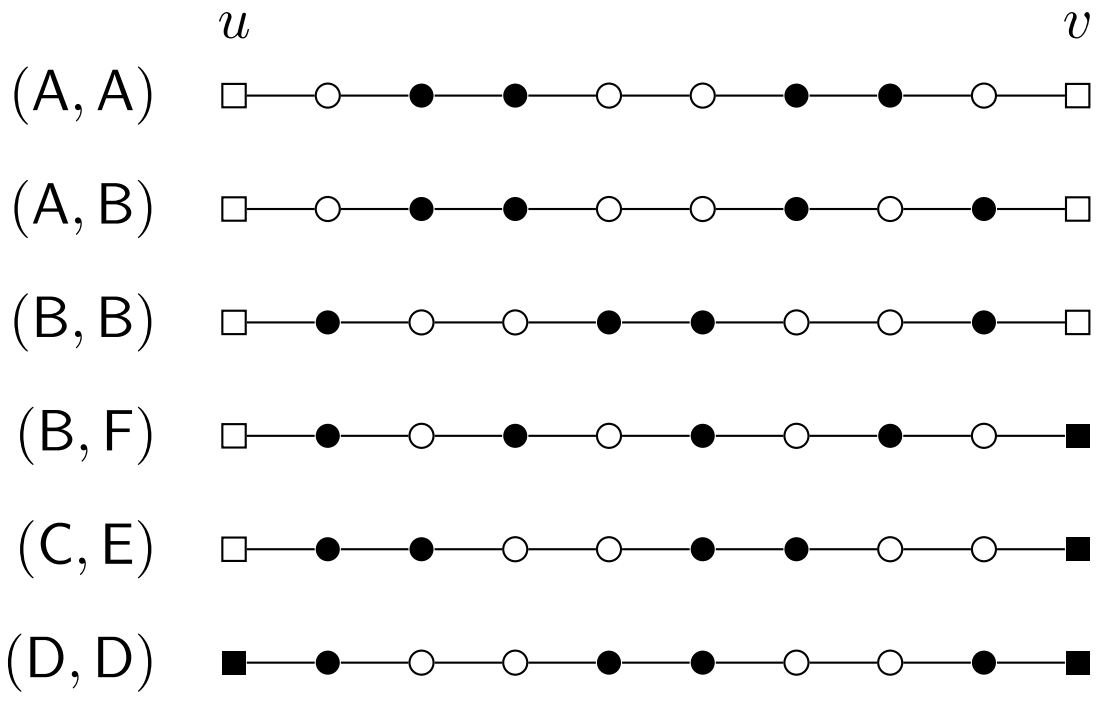
\begin{figure}[ht]
  \centering
  \begin{tikzpicture}[x=0.62cm,y=0.62cm]
    \newcommand{\pathrow}[5]{
      \begin{scope}[yshift=#1]
        \node[anchor=east] at (-0.6,0) {#2};
        \node[#3] (u) at (0,0) {};
        \foreach \c [count=\i] in {#4} {\ifnum\c=1 \node[inV] (x\i) at (\i,0) {}; \else \node[outV] (x\i) at (\i,0) {}; \fi}
        \node[#5] (v) at (9,0) {};
        \draw (u)--(x1); \foreach \i [evaluate=\i as \j using int(\i+1)] in {1,...,7} {\draw (x\i)--(x\j);} \draw (x8)--(v);
      \end{scope}}
    \pathrow{0cm}{$(\cl{A},\cl{A})$}{outT}{0,1,1,0,0,1,1,0}{outT}
    \pathrow{-0.75cm}{$(\cl{A},\cl{B})$}{outT}{0,1,1,0,0,1,0,1}{outT}
    \pathrow{-1.5cm}{$(\cl{B},\cl{B})$}{outT}{1,0,0,1,1,0,0,1}{outT}
    \pathrow{-2.25cm}{$(\cl{B},\cl{F})$}{outT}{1,0,1,0,1,0,1,0}{inT}
    \pathrow{-3cm}{$(\cl{C},\cl{E})$}{outT}{1,1,0,0,1,1,0,0}{inT}
    \pathrow{-3.75cm}{$(\cl{D},\cl{D})$}{inT}{1,0,0,1,1,0,0,1}{inT}
    \node at (0,0.75) {$u$}; \node at (9,0.75) {$v$};
  \end{tikzpicture}
  \caption{The sets of Lemma~\ref{lem:constructions} for $j=2$.
  Squares are terminals, filled when $\varepsilon_t=1$; filled circles are the vertices of $J$.}\label{fig:constructions}
\end{figure}

Figure~\ref{fig:constructions} shows the six sets for $j=2$.

We collect the properties of $P_{4j}$ that we use in the next section.
For a type $\sigma$ let $o(\sigma)=\tau_{4j}(\sigma)-2j$ and $o^w(\sigma)=\tau^w_{4j}(\sigma)-2j$.
We call these numbers the \emph{offsets} of $\sigma$.
The weak offset $o^w$ refers to weakly admissible sets and controls irredundant sets, while
$o$ refers to locally admissible sets and controls minimal dominating sets.
In the next section we need upper bounds only for $o^w$ and lower bounds only for $o$.

\begin{corollary}\label{cor:Pfacts}
Let $j\ge 1$ and $N=4j$.
The offsets of the types of $P_N$ have the following properties.
\begin{enumerate}[label=(P\arabic*),start=0]
  \item The offsets do not change if we exchange the roles of $u$ and $v$.
  \item $o(\sigma)\le o^w(\sigma)\le 0$ for every type $\sigma$.
  \item If $\varepsilon_u=\varepsilon_v=1$, then
    $o^w(\sigma)\le-1$ unless the classes are $(\cl{D},\cl{D})$, that is, unless $\sigma=(1,1;1,1,0,0,0,0)$.
    For $(\cl{E},\cl{E})$, the only type with $p_u=p_v=1$, we have $o^w(\sigma)\le-2$.
  \item If $\varepsilon_u=0$ and $\varepsilon_v=1$, then $o^w(\sigma)=0$ implies $s_u=1$.
    If moreover $p_v=1$, then $o^w(\sigma)=0$ implies that the classes are $(\cl{C},\cl{E})$, that is, $\sigma=(0,1;1,0,1,0,0,1)$.
  \item $o(\sigma)=o^w(\sigma)=0$ for the classes $(\cl{A},\cl{A})$, $(\cl{A},\cl{B})$, $(\cl{B},\cl{A})$, $(\cl{B},\cl{B})$, $(\cl{B},\cl{F})$, $(\cl{C},\cl{E})$, and $(\cl{D},\cl{D})$.
    In terms of types these are
    \[
    \begin{gathered}
      (0,0;s_u,s_v,0,0,0,0)\ \ (s_u,s_v\in\{0,1\}),\qquad (0,1;1,0,0,0,0,0), \\
      (0,1;1,0,1,0,0,1),\qquad (1,1;1,1,0,0,0,0).
    \end{gathered}
    \]
\end{enumerate}
\end{corollary}

\begin{proof}
(P0) is \eqref{eq:sym}.
The first inequality in (P1) holds since $\tau_N\le\tau^w_N$, and the second one holds by Lemma~\ref{lem:upper} since $\omega\le 0$.
For (P2) and (P3) we read Table~\ref{tab:omega} and apply Lemma~\ref{lem:upper}.
If $\varepsilon_u=\varepsilon_v=1$, then $a,b\in\{\cl{D},\cl{E},\cl{F}\}$, and
in this block of the table only $\omega(\cl{D},\cl{D})=0$, and $\omega(\cl{E},\cl{E})=-2$.
If $\varepsilon_u=0$ and $\varepsilon_v=1$, then $a\in\{\cl{A},\cl{B},\cl{C}\}$ and $b\in\{\cl{D},\cl{E},\cl{F}\}$.
In this block $\omega(a,b)=0$ only for $a\in\{\cl{B},\cl{C}\}$, which have $s_u=1$, and in the column $b=\cl{E}$ only for $a=\cl{C}$.
For (P4), Lemma~\ref{lem:constructions} together with (P0) gives $\tau_N(\sigma)\ge 2j$ for these types, and (P1) gives $\tau^w_N(\sigma)\le 2j$.
\end{proof}

\section{Upper domination of subdivisions}\label{sec:subdiv}

In this section, we prove Theorem~\ref{thm:subdiv-intro}.
Table~\ref{tab:zero} lists the types of offset $0$ that occur in the proof, together with what they mean at the two terminals.

\begin{table}[ht]
  \centering
  \small
  \begin{tblr}{colspec={c c c c c X[l]},hline{1,Z}={0.08em},hline{2}={0.05em},row{1}={font=\bfseries}}
    classes & $(\varepsilon_u,\varepsilon_v)$ & $(s_u,s_v)$ & $(r_u,r_v)$ & $(p_u,p_v)$ & effect at the terminals \\
    $(\cl{D},\cl{D})$ & $(1,1)$ & $(1,1)$ & $(0,0)$ & $(0,0)$ & both terminals in the solution; each receives one neighbor \\
    $(\cl{C},\cl{E})$ & $(0,1)$ & $(1,0)$ & $(1,0)$ & $(0,1)$ & $v$ gets the private neighbor $a_v$; $u$ must have exactly one solution neighbor \\
    $(\cl{B},\cl{F})$ & $(0,1)$ & $(1,0)$ & $(0,0)$ & $(0,0)$ & $u$ is dominated by the copy; nothing at $v$ \\
    $(\cl{A}/\cl{B},\cl{A}/\cl{B})$ & $(0,0)$ & any & $(0,0)$ & $(0,0)$ & $u$ (resp.\ $v$) is dominated by the copy if $s_u=1$ (resp.\ $s_v=1$) \\
  \end{tblr}
  \caption{The types of offset $0$ used in the proof of Theorem~\ref{thm:subdiv-intro}.
  By (P2), $(\cl{D},\cl{D})$ is the only type of offset $0$ with $\varepsilon_u=\varepsilon_v=1$, and
  by (P3), $(\cl{C},\cl{E})$ is the only type of offset $0$ with $\varepsilon_u=0$, $\varepsilon_v=1$, and $p_v=1$.}\label{tab:zero}
\end{table}

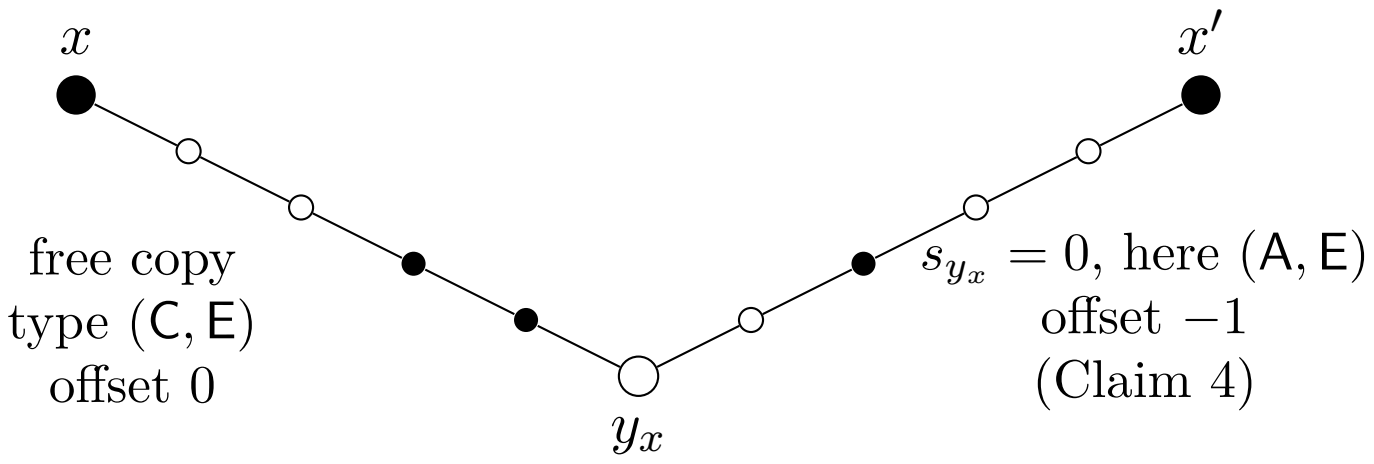
\begin{figure}[ht]
  \centering
  \begin{tikzpicture}[x=0.62cm,y=0.62cm]
    \node[inV,minimum size=2.6mm,label=above:$x$] (x) at (0,3) {};
    \node[outV,minimum size=2.6mm,label=below:$y_x$] (y) at (6,0) {};
    \node[inV,minimum size=2.6mm,label=above:$x'$] (xp) at (12,3) {};
    \foreach \i/\s in {1/inV,2/inV,3/outV,4/outV} {\node[\s] (a\i) at ($(y)!\i/5!(x)$) {};}
    \draw (y)--(a1)--(a2)--(a3)--(a4)--(x);
    \foreach \i/\s in {1/outV,2/inV,3/outV,4/outV} {\node[\s] (b\i) at ($(y)!\i/5!(xp)$) {};}
    \draw (y)--(b1)--(b2)--(b3)--(b4)--(xp);
    \node[align=center,font=\small] at (0.6,0.6) {free copy\\type $(\cl{C},\cl{E})$\\offset $0$};
    \node[align=center,font=\small] at (11.4,0.6) {$s_{y_x}=0$, here $(\cl{A},\cl{E})$\\offset $-1$\\(Claim 4)};
  \end{tikzpicture}
  \caption{The situation of Claims 1 and 4 for $j=1$.
  Filled vertices are in $D$.
  The free copy at $xy_x$ gives $x$ its private neighbor and dominates $y_x$;
  since $c_{y_x}=1$, the copy at $x'y_x$ does not dominate $y_x$ and therefore carries a unit.
  If $x$ and $x'$ both lie in $X'$, this unit is assigned to $x$.}\label{fig:charging}
\end{figure}

\begin{proof}[Proof of Theorem~\ref{thm:subdiv-intro}]
Let $N=4j$ and $G=H^{(N)}=H^{P_N}$.
By Proposition~\ref{prop:basic}(c) it is enough to show that $\Gamma(G)\ge\IR(H)+2jm$ and $\IR(G)\le\IR(H)+2jm$.
We use Lemma~\ref{lem:decomp} and Corollary~\ref{cor:Pfacts}.
By (P0) the orientation of the copies does not matter, so we may orient any copy as we like.

\emph{Lower bound.} Let $X$ be an irredundant set of $H$ with $|X|=\IR(H)$.
Adding an isolated vertex to an irredundant set keeps it irredundant, so we may assume that $X$ contains all isolated vertices of $H$.
Let $X_0$ be the set of vertices of $X$ without neighbors in $X$ and let $X_1=X\setminus X_0$.
For every $x\in X_1$ we choose $y_x\in\pn(x,X)$; since $x$ has a neighbor in $X$, we have $y_x\notin X$ and $N_H(y_x)\cap X=\{x\}$.
Let $P=\{y_x:x\in X_1\}$.
We choose the following types, all of offset $0$ by (P4) (see Table~\ref{tab:zero}).
\begin{itemize}
  \item For an edge $xx'$ with $x,x'\in X$ we choose $(\cl{D},\cl{D})$, that is, $(1,1;1,1,0,0,0,0)$.
  \item For the edge $y_xx$ with $x\in X_1$ and $u=y_x$ we choose $(\cl{C},\cl{E})$, that is, $(0,1;1,0,1,0,0,1)$.
  \item For every other edge $yx$ with $x\in X$, $y\notin X$, and $u=y$ we choose $(\cl{B},\cl{F})$, that is, $(0,1;1,0,0,0,0,0)$.
    Here $y\notin P$, since the only neighbor of $y_{x'}$ in $X$ is $x'$.
  \item For an edge $yy'$ with $y,y'\notin X$ we choose $(0,0;s_y,s_{y'},0,0,0,0)$, where
    $s_y=1$ if and only if $y\notin P$, and in the same way for $y'$.
\end{itemize}
We check (T1)--(T3).
If $x\in X_0$, then every copy at $x$ is of the third kind, with $s_x=0$, so $c_x=0$ and (T1) holds.
If $x\in X_1$, then the copy at $y_xx$ has $p_x=1$, so $\pi_x\ge1$.
If $y\in P$, then exactly one copy at $y$ has $s_y=1$, namely the copy at $y_xx$ where $y=y_x$:
copies to other vertices of $X$ do not exist, and
copies to vertices outside $X$ have $s_y=0$.
So $c_y=1$, which gives (T2) and the requirement (T3) of $r_y=1$.
Every other vertex $y\notin X$ is not isolated, has $s_y=1$ in every copy at $y$, and has $q_y=0$.
By Lemma~\ref{lem:decomp}(a) we obtain a minimal dominating set of size $|X|+2jm$, so $\Gamma(G)\ge\IR(H)+2jm$.

\emph{Upper bound: setting up.} Let $D$ be an irredundant set of $G$ and let $X=D\cap V(H)$.
For $t\in V(H)$, the number $c_t=|N_G(t)\cap D|$ counts the copies at $t$ with $s_t=1$, $q_t$ counts those with $r_t=1$, and $\pi_t$ those with $p_t=1$.
By Lemma~\ref{lem:decomp}(b), every $D\cap I_e$ is weakly admissible and (T1) and (T3) hold.
Let $\sigma_e$ be the type of $D\cap I_e$, let $o_e=o^w(\sigma_e)$, and let $\delta=-\sum_e o_e$.
By (P1), $o_e\le0$ for every $e$, so $\delta\ge 0$, and $|D|\le|X|+\sum_e\tau^w_N(\sigma_e)=|X|+2jm-\delta$.
Let $\mathcal U$ be a set of \emph{units} consisting of $-o_e$ distinct labeled elements for every edge $e$;
so an edge of offset~$-1$ carries one unit, an edge of offset $-2$ carries two distinguishable units, and $|\mathcal U|=\delta$.
We construct a set $Y\subseteq X$ and an injection $\varphi\colon Y\to\mathcal U$ such that $X\setminus Y$ is irredundant in $H$.
This gives $\IR(H)\ge|X|-|Y|\ge|X|-\delta\ge|D|-2jm$.

Let $X^0=\{x\in X:c_x=0\}$ and $X^+=X\setminus X^0$.
A vertex $x\in X^+$ has a neighbor in $D$, so by (T1) some copy at~$x$ has $p_x=1$.
We call such a copy \emph{free} if its offset is $0$.

The set $X$ need not be irredundant in $H$, for two reasons.
A vertex $x\in X^0$ is its own private neighbor in $G$, but it may have neighbors in $X$ in the graph $H$.
A vertex $x\in X^+$ obtains its private neighbor in $G$ from a copy of $P_N$, and this need not give a private neighbor of $x$ in $H$.
We build $Y$ in two rounds.
The set $Y_1$ deals with the vertices of $X^+$ without a free copy and with the edges of $H[X]$ at $X^0$ (Claims 2 and 3).
Every remaining vertex of $X^+$ has a free copy, which joins it to a vertex $y_x\notin X$ (Claim 1), and
the set $Y_2$ deals with the vertices $x$ for which $y_x$ has another neighbor among the remaining vertices of $X$ (Claim 4).
Claim 5 shows that $\varphi$ is injective on $Y=Y_1\cup Y_2$, and Claim 6 shows that $X\setminus Y$ is irredundant.
Figure~\ref{fig:charging} illustrates the following claims.

\emph{Claim 1.
A free copy $e$ at $x\in X^+$ joins $x$ to a vertex $y\notin X$, it has type $(\cl{C},\cl{E})$ with $u=y$, and $c_y=1$.} Let $y$ be the other end of $e$.
Suppose first that $y\in X$.
Then both statuses of $e$ are~$1$, and by (P2) the only type of offset $0$ is $(\cl{D},\cl{D})$, which has $p_x=0$.
This contradicts the choice of $e$, so $y\notin X$.
By (P0) we may orient $e$ with $u=y$ and $v=x$; with this orientation the flag $p_x=1$ of the free copy is the flag $p_v=1$ in (P3).
Then $\varepsilon_u=0$, $\varepsilon_v=1$, and $p_v=1$, and by (P3) the only type of offset $0$ is $(\cl{C},\cl{E})$.
This type has $r_y=1$, so $q_y\ge1$, and (T3) gives $c_y=1$.

Let $C$ be the set of vertices of $X^+$ having no free copy.
For every $x\in C$ we fix a copy $e_x$ at~$x$ with $p_x=1$; it is not free, so $o_{e_x}\le-1$.
Let $\mathcal F$ be the set of edges of $H[X]$ with at least one end in $X^0$.

\emph{Claim 2.
Every $e\in\mathcal F$ satisfies $o_e\le-1$.} Let $x\in X^0$ be an end of $e$.
Then $c_x=0$, so $s_x=0$ in $\sigma_e$.
Both ends of $e$ are in $X$, so by (P2) the only type of offset $0$ is $(\cl{D},\cl{D})$, which has $s_x=1$.
Hence $o_e\le -1$.
For instance, for $j=1$ and $e=xx'$, the word $\word{0100}$ read from $x$ has class $\cl{F}$ at~$x$ and class $\cl{E}$ at $x'$;
it gives $x'$ the private neighbor $a_{x'}$ but has only $1=2j-1$ vertices.

For every $e\in\mathcal F$ we choose an end $\mathrm{ch}(e)$ of $e$: an end in $C$ if there is one, and otherwise an end in $X^0$.
Let $Y_1=C\cup\{\mathrm{ch}(e):e\in\mathcal F\}$.
We define $\varphi$ on $Y_1$ as follows.
For $x\in C$, $\varphi(x)$ is a unit of $e_x$, and if $e_x=e_{x'}$ for different $x,x'\in C$ we choose different units.
For $x\in Y_1\setminus C$ we choose $e\in\mathcal F$ with $\mathrm{ch}(e)=x$, and $\varphi(x)$ is a unit of $e$.

\emph{Claim 3.
$\varphi$ is well defined and injective on $Y_1$.} The only point where we need two units of one copy is (i) below.
(i) Let $x\neq x'$ be in $C$ with $e_x=e_{x'}=e$.
Then $e=xx'$ has $p=1$ at both ends, and both ends are in $X$, so both statuses are $1$.
By (P2) the only such type is $(\cl{E},\cl{E})$, whose offset is at most $-2$.
So $e$ carries two units, one for $x$ and one for $x'$; and a copy has only two ends, so no third vertex of $C$ uses it.
(ii) Let $x\in C$ and $x'\in Y_1\setminus C$.
Then $\varphi(x')$ is a unit of an edge $e\in\mathcal F$ with $\mathrm{ch}(e)=x'\notin C$.
By the choice of $\mathrm{ch}$, $e$ has no end in $C$, so $e\neq e_x$.
(iii) Let $x\neq x'$ be in $Y_1\setminus C$.
Their edges $e,e'\in\mathcal F$ satisfy $\mathrm{ch}(e)=x\ne x'=\mathrm{ch}(e')$, so $e\ne e'$.

Let $X'=X\setminus Y_1$.
Every $x\in X'\setminus X^0$ is in $X^+\setminus C$, so it has a free copy.
We fix one and let $y_x\notin X$ be its other end (Claim 1).
Let $Y_2$ be the set of all $x\in X'\setminus X^0$ such that $y_x$ has a neighbor $x'\in X'\setminus\{x\}$ in $H$.
For $x\in Y_2$ we fix such an $x'$, and $\varphi(x)$ is a unit of the copy at $x'y_x$.

\emph{Claim 4.
For $x\in Y_2$ the copy at $x'y_x$ has offset at most $-1$.} By Claim 1, $c_{y_x}=1$, and the free copy at $xy_x$ has $s_{y_x}=1$.
So the copy at $x'y_x$ has $s_{y_x}=0$.
Orient it with $u=y_x$ and $v=x'$; then $\varepsilon_u=0$, $\varepsilon_v=1$, and $s_u=0$, and (P3) gives offset at most $-1$.

\emph{Claim 5.
$\varphi$ is injective on $Y=Y_1\cup Y_2$.} The sets $Y_1$ and $Y_2$ are disjoint since $Y_2\subseteq X'=X\setminus Y_1$.
Units used by $Y_1$ lie on copies $e_z$ with $z\in C$ or on edges of $\mathcal F$, and units used by $Y_2$ lie on copies $x'y_x$.
We exclude every possible collision.
(i) Two vertices of $Y_1$: Claim 3.
(ii) Two vertices $x\ne x''$ of $Y_2$: suppose that they received units of the same copy.
The end of this copy outside $X$ is $y=y_x=y_{x''}$.
Since $c_y=1$, only one copy at $y$ has $s_y=1$, and this is the free copy of $x$ and also of $x''$.
A copy has only one end in $X$, so $x=x''$, a contradiction.
(iii) A vertex $x\in Y_2$ and a vertex of $Y_1$: the copy at $x'y_x$ is not an edge of $\mathcal F$, because $y_x\notin X$.
It is not a copy $e_z$ with $z\in C$: its ends are $x'\in X'\setminus C$ (note that $C\subseteq Y_1$, so
$X'\cap C=\emptyset$) and $y_x\notin X$, whereas every copy $e_z$ has the end $z\in C$.

\emph{Claim 6.
$X''=X\setminus Y$ is irredundant in $H$.} We consider the two kinds of vertices of $X''$.
(i) Let $x\in X''\cap X^0$.
For every neighbor $x'\in X$ of $x$, the edge $xx'$ lies in $\mathcal F$ and $\mathrm{ch}(xx')\neq x$ because $x\notin Y_1$; so $x'=\mathrm{ch}(xx')\in Y_1$.
Hence $x$ has no neighbor in $X''$, and $x\in\pn(x,X'')$.
(ii) Let $x\in X''\setminus X^0$.
Then $x\in X'\setminus X^0$ and $x\notin Y_2$, so $y_x$ has no neighbor in $X'\setminus\{x\}$, and in particular none in $X''\setminus\{x\}$.
Since $y_x\notin X$ is adjacent to $x$, we get $N_H(y_x)\cap X''=\{x\}$, that is, $y_x\in\pn(x,X'')$.

By Claims 3 and 5 we have $|Y|\le|\mathcal U|=\delta$, and with Claim 6 this completes the proof.
\end{proof}

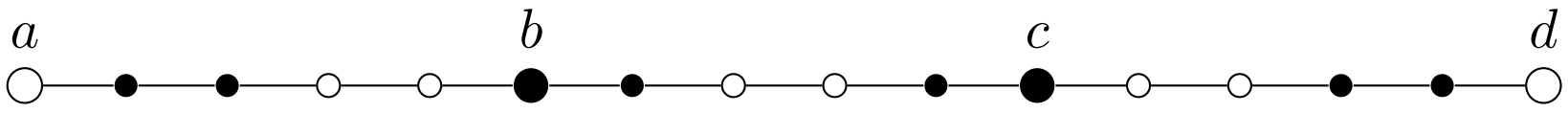
\begin{figure}[ht]
  \centering
  \begin{tikzpicture}[x=0.7cm,y=0.7cm]
    \foreach \i/\s/\n in {0/outV/a,5/inV/b,10/inV/c,15/outV/d} {\node[\s,minimum size=2.4mm,label=above:$\n$] (h\i) at (\i,0) {};}
    \foreach \i/\s in {1/inV,2/inV,3/outV,4/outV,6/inV,7/outV,8/outV,9/inV,11/outV,12/outV,13/inV,14/inV} {\node[\s] (h\i) at (\i,0) {};}
    \foreach \i [evaluate=\i as \j using int(\i+1)] in {0,...,14} {\draw (h\i)--(h\j);}
  \end{tikzpicture}
  \caption{The minimal dominating set of $P_4^{(4)}$ from Example~\ref{ex:P4}; filled vertices are in the set.}\label{fig:P4}
\end{figure}

\begin{example}\label{ex:P4}
Let $H=P_4$ with vertices $a,b,c,d$ and $j=1$.
Then $\IR(P_4)=2$, attained by $X=\{b,c\}$, with $X_1=X$, $y_b=a$, and $y_c=d$.
The construction in the lower bound chooses $(\cl{C},\cl{E})$ on $ab$ (with $u=a$), $(\cl{D},\cl{D})$ on $bc$, and
$(\cl{C},\cl{E})$ on $cd$ (with $u=d$), that is,
the words $\word{1100}$ read from $a$, $\word{1001}$, and $\word{1100}$ read from $d$.
The resulting minimal dominating set of $P_4^{(4)}$ has $2+3\cdot2=8$ vertices (Figure~\ref{fig:P4}), so
$\Gamma(P_4^{(4)})=\IR(P_4^{(4)})=8$ by Theorem~\ref{thm:subdiv-intro}.
\end{example}

\begin{remark}\label{rem:L}
(a) If $\Gamma(H)<\IR(H)$, then Theorem~\ref{thm:subdiv-intro} gives $\Gamma(H^{(4)})-\Gamma(H)>2m$.
The reason is that types such as $(0,0;1,0,0,0,0,0)$ have offset $0$: a copy of $P_{4j}$ can dominate a terminal outside the solution at no cost.

(b) The restriction to multiples of $4$ cannot be dropped.
If $L$ is odd, then every cycle of $H^{(L)}$ has even length, so
$H^{(L)}$ is bipartite and $\Gamma(H^{(L)})=\alpha(H^{(L)})$ can be computed in polynomial time \cite{CFPT81}.
An identity $\Gamma(H^{(L)})=\IR(H)+c\,m$ would then make \UIR{} polynomial, so for odd $L$ no such identity holds unless $\Pclass=\NP$.
For $L=2$ the analogous identity $\Gamma(H^{(2)})=\IR(H)+m$ fails already for $H=K_4$.
Let the vertices of $K_4$ be $0,1,2,3$ and replace the edge $xy$ with $x<y$ by the path $x\,p_{xy}\,q_{xy}\,y$.
Then
\[
  D=\{0,1,p_{02},p_{03},p_{12},p_{13},p_{23},q_{23}\}
\]
is a minimal dominating set of $K_4^{(2)}$: the vertices $0$ and $1$ have the private neighbors $p_{01}$ and $q_{01}$, each $p_{xy}$ with $y\in\{2,3\}$ and $x\in\{0,1\}$ has the private neighbor $q_{xy}$, and
$p_{23}$ and $q_{23}$ have the private neighbors $2$ and $3$.
One checks directly that $D$ dominates all vertices of $K_4^{(2)}$.
Since any two vertices of $K_4$ have the same closed neighborhood, $\IR(K_4)=1$, so $\Gamma(K_4^{(2)})\ge 8>7=\IR(K_4)+|E(K_4)|$.
\end{remark}

\section{Proof of the main theorem}\label{sec:main}

In this section, we prove Theorem~\ref{thm:main-intro}.
We begin with part (a).

\begin{proof}[Proof of Theorem~\ref{thm:main-intro}(a)]
Let $G$ be a planar graph with $\Delta(G)\le 3$ and $m_G$ edges, let $H=G'$ be as in Section~\ref{sec:IR}, and let $j=\lceil k/4\rceil$.
Then $H$ has $m_H=8m_G$ edges, and by Theorems~\ref{thm:IR} and~\ref{thm:subdiv-intro},
\[
  \Gamma\bigl(H^{(4j)}\bigr)=\IR\bigl(H^{(4j)}\bigr)=\alpha(G)+3m_G+2j\,m_H=\alpha(G)+(3+16j)\,m_G.
\]
The graph $H^{(4j)}$ can be constructed in polynomial time, and it is planar and subcubic.
The subdivision vertices have degree $2$, so all vertices of degree $3$ of $H^{(4j)}$ are vertices of $H=G'$, not only vertices of $G$.
A path between two distinct vertices of $H$ in $H^{(4j)}$ contains all $4j$ internal vertices of at least one subdivided edge, so
any two vertices of degree $3$ are at distance at least $4j+1>k$.
For $1\le i\le k$, the two vertices of degree $3$ of an induced $H_i$ would have degree $3$ in $H^{(4j)}$ and would be at distance $i\le k$.
Therefore $H^{(4j)}$ is $(H_1,\dots,H_k)$-free.
Every cycle of $H^{(4j)}$ arises from a cycle of $H$ of length at least $3$, so the girth of $H^{(4j)}$ is at least $3(4j+1)>k$.
Thus $H^{(4j)}\in\cZ_k$, and the hardness of both problems follows from the hardness of \MIS{} on planar graphs of maximum degree $3$ \cite{GJS76}.
\end{proof}

\begin{figure}[ht]
  \centering
  \begin{tikzpicture}[x=0.55cm,y=0.55cm]
    \foreach \i in {1,...,7} {\draw (1,-\i)--(7,-\i);}
    \foreach \i in {1,...,6} {\foreach \j in {1,...,7} {\pgfmathparse{int(mod(\i+\j,2))}\ifnum\pgfmathresult=0 \draw (\j,-\i)--(\j,-\i-1); \fi}}
    \foreach \i in {1,...,7} {\foreach \j in {1,...,7} {
        \pgfmathparse{(\i>=3 && \i<=5 && \j>=3 && \j<=5) ? 1 : 0}
        \ifnum\pgfmathresult=1 \node[inV] at (\j,-\i) {}; \else \node[outV] at (\j,-\i) {}; \fi}}
  \end{tikzpicture}
  \caption{The wall $W_7$.
  The nine filled vertices are the inner vertices: each has degree $3$, and so do its three neighbors.}\label{fig:wall}
\end{figure}
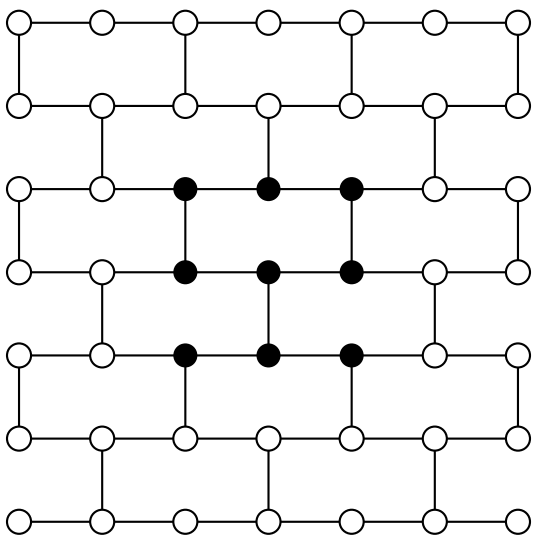

To prove the minimality of $\cS$ we need a bound on the tree-width of graphs in $\cZ_k$ which exclude a forest of tripods.
We use the following three facts.
For $w\ge 5$ let $W_w$ be the \emph{wall} obtained from the $w\times w$ grid with vertices $(i,j)$, $1\le i,j\le w$, by deleting every vertical edge $(i,j)(i+1,j)$ with $i+j$ odd.
\begin{enumerate}[label=(W\arabic*)]
  \item (Excluded Grid Theorem \cite{RS86}, see also \cite[Theorem~12.6.3]{Die25}.) For every $w$ there is $t(w)$ such that every graph of tree-width at least $t(w)$ contains the $w\times w$ grid as a minor.
  \item $W_w$ is a subgraph, and hence a minor, of the $w\times w$ grid.
    The two possible vertical edges at $(i,j)$ are kept according to the parities of $i-1+j$ and $i+j$, which are different.
    So at most one of them is kept, and $\Delta(W_w)\le 3$.
    If $2\le i,j\le w-1$, then $(i,j)$ has two horizontal edges and exactly one vertical edge, so it has degree $3$.
    Consequently, every \emph{inner} vertex $(i,j)$ with $3\le i,j\le w-2$ has degree $3$ and all its three neighbors have degree $3$.
    There are $(w-4)^2$ inner vertices.
  \item (\cite[Proposition~1.7.3]{Die25}.) If $\Delta(Y)\le 3$, then every graph containing $Y$ as a minor contains a subdivision of $Y$ as a subgraph.
\end{enumerate}
Figure~\ref{fig:wall} shows the wall $W_7$ and its inner vertices.

\begin{lemma}\label{lem:tw}
For every $F\in\cS$ there are integers $k_F$ and $t_F$ such that every graph in $\cZ_{k}\cap\Free(F)$ with $k\ge k_F$ has tree-width less than $t_F$.
\end{lemma}

\begin{figure}[ht]
  \centering
  \begin{tikzpicture}[x=0.5cm,y=0.5cm]
    \newcommand{\stepbase}{\foreach \i in {0,...,3} {\node[outV] (q\i) at (\i,0) {};} \draw (q0)--(q1)--(q2)--(q3); \node[inV,label=below:{\small$b$}] at (q0) {}; \node[inV,label=below:{\small$b'$}] at (q3) {};}
    \newcommand{\stepends}{\node[outV] (x1) at (-0.8,0.8) {}; \node[outV] (x2) at (-0.8,-0.8) {}; \node[outV] (y1) at (3.8,0.8) {}; \node[outV] (y2) at (3.8,-0.8) {}; \draw (x1)--(q0)--(x2) (y1)--(q3)--(y2);}
    \begin{scope}
      \stepbase \node[outV] (z) at (1.5,1.6) {}; \node[outV] (x2) at (-0.8,-0.8) {}; \node[outV] (y2) at (3.8,-0.8) {}; \draw (q0)--(x2) (q3)--(y2); \draw[very thick] (q0)--(z)--(q3);
      \node[font=\small,text width=2.6cm,align=center] at (1.5,-2.2) {$x_1=y_1$};
    \end{scope}
    \begin{scope}[xshift=3.6cm]
      \stepbase \stepends \draw[very thick,dashed] (x1)--(x2);
      \node[font=\small,text width=2.6cm,align=center] at (1.5,-2.2) {$x_1x_2\in E(G)$};
    \end{scope}
    \begin{scope}[xshift=7.2cm]
      \stepbase \stepends \draw[very thick,dashed] (x1) to[bend left=35] (y1);
      \node[font=\small,text width=2.6cm,align=center] at (1.5,-2.2) {$x_1y_1\in E(G)$};
    \end{scope}
    \begin{scope}[xshift=10.8cm]
      \stepbase \stepends \draw[very thick,dashed] (x1) to[bend left=30] (q2);
      \node[font=\small,text width=2.6cm,align=center] at (1.5,-2.2) {$x_1q_2\in E(G)$};
    \end{scope}
  \end{tikzpicture}
  \caption{The four configurations in Step~1 of the proof of Lemma~\ref{lem:tw}, for $d=3$.
  The thick or dashed edges close a cycle of length $d+2$, $3$, $d+3$, and at most $d+2$, respectively.}\label{fig:shortcycles}
\end{figure}
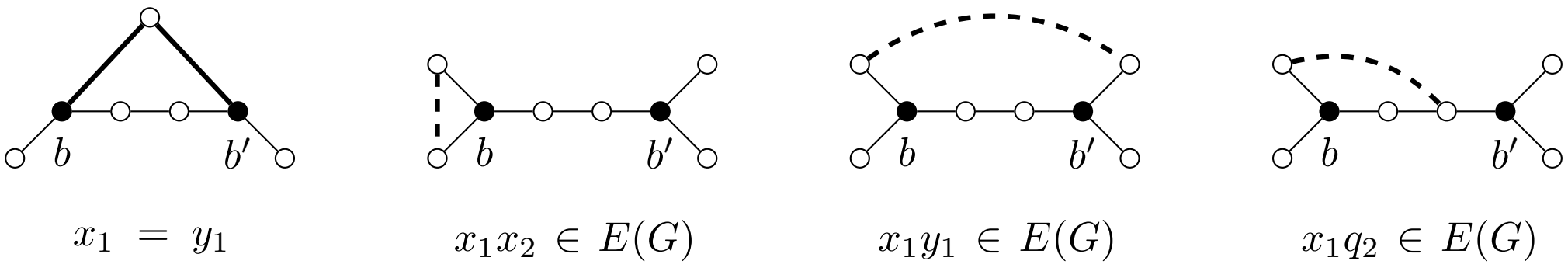

\begin{proof}
Let $F$ have $r$ components and $p$ vertices, let $k_F=2p+3$, and let $G\in\cZ_k$ with $k\ge k_F$.

We use the following fact repeatedly: since $G$ is $(C_3,\dots,C_k)$-free and a shortest cycle of a graph is induced, $G$ has no cycle of length at most $k$.

\emph{Step 1: any two vertices of degree $3$ in $G$ are at distance at least $k-2\ge 2p+1$.} Suppose that $b$ and $b'$ have degree $3$ and are at distance $d\le k-3$, and
let $Q=b\,q_1\cdots q_{d-1}\,b'$ be a shortest path between them.
Since $Q$ is a shortest path, it is induced, $b$ has exactly one neighbor on $Q$, and so does $b'$.
Let $x_1,x_2$ be the other neighbors of $b$ and $y_1,y_2$ those of $b'$.
If $x_1,x_2,y_1,y_2$ are distinct and the only edges among $V(Q)\cup\{x_1,x_2,y_1,y_2\}$ are those of $Q$ and the four edges $bx_1,bx_2,b'y_1,b'y_2$, then
these vertices induce $H_d$ with $d\le k$, which is impossible.
Otherwise one of the following holds, and each gives a cycle of length at most $d+3\le k$.
\begin{itemize}
  \item Some $x_i$ equals some $y_j$: the cycle $b\,Q\,b'\,y_j\,b$ has length $d+2$.
  \item $x_1x_2$ or $y_1y_2$ is an edge: a triangle.
  \item Some $x_i$ is adjacent to some $y_j$: the cycle $b\,Q\,b'\,y_j\,x_i\,b$ has length $d+3$.
  \item Some $x_i$ is adjacent to a vertex $q$ of $Q$ other than $b$:
    the cycle formed by $x_i$ and the subpath of $Q$ from $b$ to $q$ has length at most $d+2$; the same holds for $y_j$ and $b'$.
\end{itemize}
In every case we have a contradiction.
Figure~\ref{fig:shortcycles} shows the four cases.

Now let $M=r\cdot 3\cdot 2^{2p+2}$, choose $w\ge5$ with $(w-4)^2>M$, and suppose that $\tw(G)\ge t(w)$.
By (W1), (W2), and (W3), $G$ contains a subdivision $W'$ of $W_w$ as a subgraph.
A branch vertex of $W'$ which corresponds to a vertex of degree $3$ of $W_w$ has degree $3$ in the subcubic graph $G$, and all its edges in $G$ are edges of $W'$.

\emph{Step 2: around an inner branch vertex the ball of radius $p$ induces $S_{p,p,p}$.} Let $b$ be the branch vertex corresponding to an inner vertex of $W_w$.
By (W2), the three neighbors of this inner vertex have degree $3$.
So in $W'$ we have three internally disjoint paths $Q_1,Q_2,Q_3$ from $b$ to vertices of degree $3$ in $G$, and
by Step 1 each of them has length at least $2p+1$.
For $1\le s\le p$ let $q_i^s$ be the vertex of $Q_i$ at distance $s$ from $b$ along $Q_i$.
By Step 1, every vertex at distance at most $2p$ from $b$ in $G$, other than $b$, has degree at most $2$ in $G$.
We show by induction on $h\le p$ that the set $B_h$ of vertices at distance at most $h$ from $b$ in $G$ is $\{b\}\cup\{q_i^s:1\le i\le3,\ 1\le s\le h\}$.
For $h=0$ this is clear, and $N_G(b)=\{q_1^1,q_2^1,q_3^1\}$ since $b$ has degree $3$ and these are its neighbors in $W'$; this gives $h=1$.
Let $1\le h<p$.
Every vertex $q_i^s$ with $1\le s\le h$ has degree at most $2$ in $G$ and has the two neighbors $q_i^{s-1}$ and $q_i^{s+1}$ on $Q_i$ (with $q_i^0=b$), so these are all its neighbors.
Hence $B_{h+1}=B_h\cup\{q_1^{h+1},q_2^{h+1},q_3^{h+1}\}$.
The vertices $q_i^s$ are distinct because the paths $Q_i$ are internally disjoint.
Finally, an edge of $G[B_p]$ that is not an edge of the paths would join two vertices of $B_p$ and close a cycle of length at most $2p+1<k$.
Hence $G[B_p]$ is $S_{p,p,p}$.

\emph{Step 3: $F$ is an induced subgraph of $G$.} A ball of radius $2p+1$ in a subcubic graph has at most $1+3\cdot 2^{2p+1}\le 3\cdot2^{2p+2}$ vertices.
Since there are more than $M$ branch vertices corresponding to inner vertices, we can choose $r$ of them greedily:
after each choice we discard the at most $3\cdot 2^{2p+2}$ branch vertices within distance $2p+1$ of the chosen one.
The chosen vertices are pairwise at distance greater than $2p+1$.
Hence their balls of radius $p$ are disjoint, and an edge between two of these balls would give a distance of at most $2p+1$.
By Step 2, the balls induce $rS_{p,p,p}$.
Every tripod with at most $p$ vertices is an induced subgraph of $S_{p,p,p}$, so $F$ is an induced subgraph of $G$.

Therefore every graph in $\cZ_k\cap\Free(F)$ has tree-width less than $t_F:=t(w)$.
\end{proof}

Now we can prove part (b) of Theorem~\ref{thm:main-intro}.

\begin{proof}[Proof of Theorem~\ref{thm:main-intro}(b)]
Let $\Pi$ be one of the two problems.
By Theorem~\ref{thm:main-intro}(a) every $\cZ_k$ is hard for $\Pi$, and
$\cS=\bigcap_k\cZ_k$ by Lemma~\ref{lem:intersection}, so $\cS$ is a limit class.
It remains to show that $\cS$ is a minimal limit class.
Suppose that a limit class $X$ is properly contained in $\cS$, and let $F\in\cS\setminus X$.
Since $X$ is hereditary, $X\subseteq\Free(F)$.
Also $X\subseteq\cS\subseteq\cZ_k$ for every $k$.
Let $k\ge k_F$.
The class $\cZ_k\cap\Free(F)$ is finitely defined and contains the limit class $X$, so it is hard for $\Pi$ by Theorem~\ref{thm:Alekseev}(a).
On the other hand, by Lemma~\ref{lem:tw} its graphs have bounded tree-width.
For such graphs a tree decomposition of bounded width can be found in linear time \cite{Bod96}, and
bounded tree-width implies bounded clique-width \cite{CO00}.
Both properties are expressible in monadic second-order logic with quantification over vertex sets:
\begin{gather*}
  \mathrm{irr}(S)\ :\ \forall x\in S\ \exists y\,\bigl(y\in N[x]\wedge\forall z\in S\,(z\neq x\to y\notin N[z])\bigr), \\
  \mathrm{dom}(S)\ :\ \forall y\ \exists x\in S\ \ y\in N[x],
\end{gather*}
where $y\in N[x]$ abbreviates $y=x\vee\mathrm{adj}(x,y)$.
By Proposition~\ref{prop:basic}(a), $S$ is a minimal dominating set if and only if $\mathrm{dom}(S)\wedge\mathrm{irr}(S)$.
So $\Pi$ asks for the maximum size of a set satisfying an MSO formula, and
it can be solved in polynomial time on graphs of bounded clique-width \cite{CMR00}.
This contradicts $\Pclass\neq\NP$.
\end{proof}

Together with the result of \cite{AHL18} and Theorem~\ref{thm:Alekseev}, Theorem~\ref{thm:main-intro} gives the following necessary conditions for tractability.

\begin{corollary}\label{cor:finite}
Assume $\Pclass\neq\NP$ and let $M$ be a finite set of graphs.
If \UDS{} can be solved in polynomial time on $\Free(M)$, then $M$ contains a forest of tripods and $M$ contains a graph from $\cQ^*(\cS)$.
If \UIR{} can be solved in polynomial time on $\Free(M)$, then $M$ contains a forest of tripods.
\end{corollary}

\begin{proof}
Both $\cS$ and $\cQ^*(\cS)$ are hereditary boundary classes for \UDS{}, and $\cS$ is a boundary class for \UIR{}.
If $M\cap\cS=\emptyset$, then $\cS\subseteq\Free(M)$, and $\Free(M)$ is \NP{}-hard for both problems by Theorem~\ref{thm:Alekseev}.
The same argument works for $\cQ^*(\cS)$ and \UDS{}.
\end{proof}

\section{Concluding remarks}\label{sec:concl}

We have shown that \UDS{} has at least two boundary classes, $\cS$ and $\cQ^*(\cS)$, and that $\cS$ is a boundary class for \UIR{}.
The two classes are different, since $\cQ^*(\cS)$ contains a triangle and $\cS$ does not.
Two different boundary classes are incomparable, because both are minimal limit classes;
so neither class contains the other, and each of them gives its own necessary condition in Corollary~\ref{cor:finite}.
We do not know whether there are other boundary classes for either problem, and
the conjecture of \cite{AHL18} that \UDS{} admits a complexity dichotomy on finitely defined classes remains open.
A natural next step is a complete classification of the classes $\Free(M)$, where
$M$ is a set of graphs with at most five vertices, in the spirit of the dichotomy for \MDS{} in \cite{Mal16}.
Corollary~\ref{cor:finite} gives the hardness side of such a classification.
For \UIR{} the first open question is whether $\cQ^*(\cS)$ is a boundary class as well.

Theorem~\ref{thm:subdiv-intro} describes $\Gamma(H^{(L)})$ for $L\equiv 0\pmod 4$, and
Remark~\ref{rem:L} shows that the same formula fails for odd $L$ unless $\Pclass=\NP$ and fails for $L=2$.
It would be interesting to describe $\Gamma(H^{(L)})$ for $L\equiv 2\pmod 4$.

\section*{Acknowledgments}
The author thanks Prof.~Mikhail Moshkov for instilling the spirit of research in the general area of theoretical computer science, and
Prof.~Vadim Lozin for introducing the author to this wonderful world of graph theory.
The author also thanks the students who work with the author in this direction for their questions and comments on the material of this paper.

\section*{Declaration of competing interest}
The author declares that there are no known competing financial interests or personal relationships that could have appeared to influence the work reported in this paper.

\section*{Funding}
This research did not receive any specific grant from funding agencies in the public, commercial, or not-for-profit sectors.

\section*{Data availability}

No data were used for the research described in this article.

\section*{Declaration of generative AI and AI-assisted technologies in the manuscript preparation process}
During the preparation of this work the author used Claude (Anthropic; model Opus~5.5, through the Claude Code tool) in order to draft and edit the text, to help develop and check the proofs, and to search the literature.
Claude was also used to write small computer programs that checked the main identity and several lemmas on small graphs;
these checks are not part of any proof in the paper.
After using the AI tool, the author reviewed and edited the content as needed and takes full responsibility for the content of the published article.


\begin{thebibliography}{99}
\bibitem{AHL18} H. AbouEisha, S. Hussain, V. Lozin, J. Monnot, B. Ries, V. Zamaraev, Upper domination: towards a dichotomy through boundary properties, Algorithmica 80(10) (2018) 2799--2817, doi:10.1007/s00453-017-0346-9.
\bibitem{Ale03} V.E. Alekseev, On easy and hard hereditary classes of graphs with respect to the independent set problem, Discrete Appl. Math. 132(1--3) (2003) 17--26, doi:10.1016/S0166-218X(03)00387-1.
\bibitem{ABKL07} V.E. Alekseev, R. Boliac, D.V. Korobitsyn, V.V. Lozin, \NP{}-hard graph problems and boundary classes of graphs, Theoret. Comput. Sci. 389(1--2) (2007) 219--236, doi:10.1016/j.tcs.2007.09.013.
\bibitem{AKL04} V.E. Alekseev, D.V. Korobitsyn, V.V. Lozin, Boundary classes of graphs for the dominating set problem, Discrete Math. 285(1--3) (2004) 1--6, doi:10.1016/j.disc.2004.04.010.
\bibitem{BBCF16} C. Bazgan, L. Brankovic, K. Casel, H. Fernau, On the complexity landscape of the domination chain, in: S. Govindarajan, A. Maheshwari (Eds.), Algorithms and Discrete Applied Mathematics (CALDAM 2016), Lecture Notes in Comput. Sci. 9602, Springer, Cham, 2016, pp. 61--72, doi:10.1007/978-3-319-29221-2\_6.
\bibitem{BBCF20} C. Bazgan, L. Brankovic, K. Casel, H. Fernau, Domination chain: characterisation, classical complexity, parameterised complexity and approximability, Discrete Appl. Math. 280 (2020) 23--42, doi:10.1016/j.dam.2019.10.005.
\bibitem{BBCJ16} C. Bazgan, L. Brankovic, K. Casel, H. Fernau, K. Jansen, K.-M. Klein, M. Lampis, M. Liedloff, J. Monnot, V.Th. Paschos, Upper domination: complexity and approximation, in: V. M\"akinen, S.J. Puglisi, L. Salmela (Eds.), Combinatorial Algorithms (IWOCA 2016), Lecture Notes in Comput. Sci. 9843, Springer, Cham, 2016, pp. 241--252, doi:10.1007/978-3-319-44543-4\_19.
\bibitem{BBC18} C. Bazgan, L. Brankovic, K. Casel, H. Fernau, K. Jansen, K.-M. Klein, M. Lampis, M. Liedloff, J. Monnot, V.Th. Paschos, The many facets of upper domination, Theoret. Comput. Sci. 717 (2018) 2--25, doi:10.1016/j.tcs.2017.05.042.
\bibitem{Bod96} H.L. Bodlaender, A linear-time algorithm for finding tree-decompositions of small treewidth, SIAM J. Comput. 25(6) (1996) 1305--1317, doi:10.1137/S0097539793251219.
\bibitem{CFHJ90} G.A. Cheston, G. Fricke, S.T. Hedetniemi, D.P. Jacobs, On the computational complexity of upper fractional domination, Discrete Appl. Math. 27(3) (1990) 195--207, doi:10.1016/0166-218X(90)90065-K.
\bibitem{CFPT81} E.J. Cockayne, O. Favaron, C. Payan, A.G. Thomason, Contributions to the theory of domination, independence and irredundance in graphs, Discrete Math. 33(3) (1981) 249--258, doi:10.1016/0012-365X(81)90268-5.
\bibitem{CHM78} E.J. Cockayne, S.T. Hedetniemi, D.J. Miller, Properties of hereditary hypergraphs and middle graphs, Canad. Math. Bull. 21(4) (1978) 461--468, doi:10.4153/CMB-1978-079-5.
\bibitem{CMR00} B. Courcelle, J.A. Makowsky, U. Rotics, Linear time solvable optimization problems on graphs of bounded clique-width, Theory Comput. Syst. 33(2) (2000) 125--150, doi:10.1007/s002249910009.
\bibitem{CO00} B. Courcelle, S. Olariu, Upper bounds to the clique width of graphs, Discrete Appl. Math. 101(1--3) (2000) 77--114, doi:10.1016/S0166-218X(99)00184-5.
\bibitem{Die25} R. Diestel, Graph Theory, 6th ed., Graduate Texts in Mathematics 173, Springer, Berlin, 2025.
\bibitem{FFHJ94} M.R. Fellows, G. Fricke, S.T. Hedetniemi, D.P. Jacobs, The private neighbor cube, SIAM J. Discrete Math. 7(1) (1994) 41--47, doi:10.1137/S0895480191199026.
\bibitem{GJS76} M.R. Garey, D.S. Johnson, L. Stockmeyer, Some simplified \NP{}-complete graph problems, Theoret. Comput. Sci. 1(3) (1976) 237--267, doi:10.1016/0304-3975(76)90059-1.
\bibitem{HHS98} T.W. Haynes, S.T. Hedetniemi, P.J. Slater, Fundamentals of Domination in Graphs, Monographs and Textbooks in Pure and Applied Mathematics 208, Marcel Dekker, New York, 1998.
\bibitem{JP90} M.S. Jacobson, K. Peters, Chordal graphs and upper irredundance, upper domination and independence, Discrete Math. 86(1--3) (1990) 59--69, doi:10.1016/0012-365X(90)90349-M.
\bibitem{KLMT11} N. Korpelainen, V.V. Lozin, D.S. Malyshev, A. Tiskin, Boundary properties of graphs for algorithmic graph problems, Theoret. Comput. Sci. 412(29) (2011) 3545--3554, doi:10.1016/j.tcs.2011.03.001.
\bibitem{Mal16} D.S. Malyshev, A complexity dichotomy and a new boundary class for the dominating set problem, J. Comb. Optim. 32(1) (2016) 226--243, doi:10.1007/s10878-015-9872-z.
\bibitem{RS86} N. Robertson, P.D. Seymour, Graph minors. V. Excluding a planar graph, J. Combin. Theory Ser. B 41(1) (1986) 92--114, doi:10.1016/0095-8956(86)90030-4.
\end{thebibliography}
\end{document}